\documentclass{amsart}

\usepackage{titlesec}
\usepackage{amssymb,mathtools}
\usepackage{tikz-cd}
\usepackage[numbers]{natbib}
\usetikzlibrary{arrows.meta}

\newlength{\commutativecellwidth}
\newcommand{\commutativecells}[1]{%
  \settowidth{\commutativecellwidth}{$\displaystyle #1$}%
  \addtolength{\commutativecellwidth}{0.7em}%
  \tikzcdset{diagrams={column sep=2.5em,row sep=2.5em},
    cells={minimum width=\commutativecellwidth,
      minimum height=2em,inner sep=0.35em,outer sep=0pt},
    equal/.style={/tikz/double,/tikz/double distance=0.6pt,
      /tikz/arrows=-}}}

\makeatletter
\providecommand\@dotsep{4.5}
\renewcommand*\l@section{\@dottedtocline{1}{1.5em}{3em}}
\renewcommand*\l@subsection{\@dottedtocline{2}{3.0em}{3.8em}}
\makeatother

\titleformat{\section}{\normalfont\bfseries\Large}{\thesection}{1em}{}
\titlespacing*{\section}{0pt}{3.5ex plus 1ex minus .2ex}{2.3ex plus .2ex}
\titleformat{\subsection}{\normalfont\bfseries\large}{\thesubsection}{1em}{}
\titlespacing*{\subsection}{0pt}{2.5ex plus 1ex minus .2ex}{1.5ex plus .2ex}

\newtheorem{theorem}{Theorem}[section]
\newtheorem{lemma}[theorem]{Lemma}
\newtheorem{corollary}[theorem]{Corollary}
\newtheorem{proposition}[theorem]{Proposition}
\newtheorem{example}[theorem]{Example}
\theoremstyle{definition}
\newtheorem{definition}[theorem]{Definition}
\newtheorem{remark}[theorem]{Remark}
\numberwithin{equation}{section}

\renewcommand{\hom}{\operatorname{Hom}}
\newcommand{\ext}{\operatorname{Ext}}
\renewcommand{\mod}{\operatorname{mod}}
\newcommand{\mmod}{m\text{-}\mod}
\newcommand{\tors}{\operatorname{tors}}
\newcommand{\stors}{\operatorname{stors}}
\newcommand{\ptors}{\operatorname{ptors}}
\newcommand{\proj}{\operatorname{proj}}
\newcommand{\coker}{\operatorname{coker}}
\newcommand{\im}{\operatorname{im}}
\newcommand{\add}{\operatorname{add}}
\newcommand{\filt}{\operatorname{Filt}}
\newcommand{\fac}{\operatorname{Fac}}
\newcommand{\filter}{\mathbf{Filter}}

\newcommand{\cA}{\mathcal A}
\newcommand{\cB}{\mathcal B}
\newcommand{\cC}{\mathcal C}
\newcommand{\cD}{\mathcal D}
\newcommand{\cE}{\mathcal E}
\newcommand{\cF}{\mathcal F}
\newcommand{\cH}{\mathcal H}
\newcommand{\cI}{\mathcal I}
\newcommand{\cL}{\mathcal L}
\newcommand{\cP}{\mathcal P}
\newcommand{\cQ}{\mathcal Q}
\newcommand{\cR}{\mathcal R}
\newcommand{\cS}{\mathcal S}
\newcommand{\cT}{\mathcal T}
\newcommand{\cU}{\mathcal U}
\newcommand{\cV}{\mathcal V}
\newcommand{\cW}{\mathcal W}
\newcommand{\cX}{\mathcal X}
\newcommand{\cY}{\mathcal Y}

\newcommand{\bC}{\mathbb C}
\newcommand{\bZ}{\mathbb Z}

\title{Stability Data and $m$-Maximal Green Sequences in Extended Module Categories}
\author{Fang Li}
\author[Kangping Qu]{Kangping Qu\textsuperscript{*}}
\date{\today}

\thanks{School of Mathematical Sciences, Zhejiang University, 866 Yuhangtang Road, Hangzhou, Zhejiang 310058, China.}
\thanks{Fang Li (\href{mailto:fangli@zju.edu.cn}{\nolinkurl{fangli@zju.edu.cn}}). \textsuperscript{*}Kangping Qu, corresponding author (\href{mailto:qukp.zju@gmail.com}{\nolinkurl{qukp.zju@gmail.com}}).}

\usepackage[colorlinks=true,linkcolor=blue,citecolor=blue,urlcolor=blue]{hyperref}
\hypersetup{pdftitle={Stability Data and m-Maximal Green Sequences in Extended Module Categories}}

\begin{document}

\begin{abstract}
In this paper, we introduce the notions of stability data and $m$-maximal green sequences in the $m$-extended module category $\mmod A$ of a finite-dimensional algebra $A$. We prove that for a cover in the poset of positive torsion classes, if one endpoint is functorially finite, then both endpoints are functorially finite and the heart of the interval contains a unique brick up to isomorphism. These bricks yield bijections among finite $m$-maximal green sequences, finite complete backward $\hom^{\leq0}$-orthogonal sequences of bricks, and finest stability data with finitely many phases. For the infinite case, we characterize when an $m$-maximal green sequence can be induced by a finest stability data. When $m\ge2$, we give an example of an $m$-maximal green sequence for which this fails.
\end{abstract}

\maketitle

{\small
}

\setcounter{tocdepth}{2}
\tableofcontents

\section{Introduction}

Extended module categories were introduced by Zhou~\cite{Zhou} to study $(m+1)$-term silting complexes and to extend $\tau$-tilting theory using Auslander--Reiten translations in these categories. Since then, a lot of work has focused on extended module categories—see, for example, \cite{GZ,LiuZhou,WeiZhou}.

Let $A$ be a finite-dimensional algebra over an algebraically closed field $\mathbf{k}$ and let $m$ be a positive integer. The $m$-extended module category $\mmod A$ is the full subcategory of $D^b(\mod A)$ consisting of objects with cohomology concentrated in degrees $-(m-1),\ldots,0$. For $m=1$, it is the ordinary module category $\mod A$.

A pair $(\cT,\cF)$ of full subcategories of $\mmod A$ is an \textbf{$s$-torsion pair} \cite{AET} if both $\hom(\cT,\cF)$ and $\hom(\cT,\cF[-1])$ vanish and each object $\mathbf{X}\in\mmod A$ admits a triangle $\mathbf{T}\to\mathbf{X}\to\mathbf{F}\to\mathbf{T}[1]$ with $\mathbf{T}\in\cT$ and $\mathbf{F}\in\cF$. The subcategory $\cT$ is then called an \textbf{$s$-torsion class}. We write $\stors A$ for the poset of $s$-torsion classes in $\mmod A$ ordered by inclusion.

We also consider the poset $\ptors A$ of positive torsion classes. A pair $(\cT,\cF)$ is positive if $\cT={}^\perp\cF$, $\cF=\cT^\perp$, and $\hom(\cT,\cF[q])=0$ for all $q<0$. Every $s$-torsion pair is positive \cite[Remark~1.11]{Zhou} and every functorially finite positive torsion class is an $s$-torsion class \cite[Proposition~4.9]{Gupta}. When $m=1$, both positive torsion classes and $s$-torsion classes coincide with the ordinary torsion classes.

The following proposition was proved for $m=1$ by Demonet, Iyama and Jasso \cite{DIJ} in terms of support $\tau$-tilting modules. For general $m$, we consider an inclusion of positive torsion classes in which one endpoint is functorially finite.

\begin{proposition}[Proposition~\ref{prop:relative-mutation}]\label{prop:intro-relative-mutation}
Let $\cT\subsetneq\cT'$ be positive torsion classes in $\mmod A$. If $\cT'$ is functorially finite, then there is a brick $\mathbf{B}\in\cT'\cap\cT^\perp$ such that $\cT'_{\mathbf{B}}\coloneqq\cT'\cap{}^\perp\mathbf{B}$ is an irreducible left mutation of $\cT'$ satisfying $\cT\subseteq\cT'_{\mathbf{B}}\subsetneq\cT'$ and $\cH_{[\cT'_{\mathbf{B}},\cT']}=\filt(\mathbf{B})$.
\end{proposition}

It follows that the covers incident to a functorially finite $s$-torsion class coincide in $\ptors A$ and $\stors A$. We describe each such cover by the unique brick in its interval heart. For $m=1$, Barnard, Carroll and Zhu~\cite{BCZ} provided the corresponding description of covers.

\begin{theorem}[Theorem~\ref{thm:canonical-cover}]\label{thm:intro-canonical-cover}
Let $\cT\lessdot\cT'$ be a cover in $\ptors A$ or in $\stors A$. Suppose that $\cT'$ is functorially finite. Then $\cT$ is a functorially finite $s$-torsion class and an irreducible left mutation of $\cT'$. The inclusion is a cover in both $\ptors A$ and $\stors A$. The interval heart $\cH_{[\cT,\cT']}$ is an abelian length category whose unique simple object $\mathbf{B}$ is also its unique brick, up to isomorphism. Moreover,
\[
\cH_{[\cT,\cT']}=\filt(\mathbf{B}),\qquad\cT=\cT'\cap{}^\perp\mathbf{B},\qquad\cT'=\filt(\cT\cup\{\mathbf{B}\}).
\]
\end{theorem}

The dual statements of Proposition~\ref{prop:intro-relative-mutation} and Theorem~\ref{thm:intro-canonical-cover} hold for irreducible right mutations (see Remark~\ref{rem:dual-mutations}).

Maximal green sequences were introduced by Keller~\cite{KD} as certain sequences of mutations of framed quivers. They give rise to quantum dilogarithm identities and are used to compute refined Donaldson--Thomas invariants. In the categorification of quiver mutation described in \cite[Theorems~5.1 and~5.3]{KD}, maximal green sequences correspond to finite maximal chains of torsion classes in the associated module category. This correspondence leads to the definition of a maximal green sequence in an abelian category as a maximal chain of torsion classes \cite{LQ}.

Stability theory was introduced by Mumford~\cite{Mumford} for vector bundles on curves. Rudakov~\cite{Rudakov} formulated it in abelian categories via the see-saw property; in a length category, a stability function assigns to each nonzero object its Harder--Narasimhan filtration. Gorodentsev, Kuleshov and Rudakov~\cite{GKR} defined stability data on a triangulated category in terms of ordered semistable subcategories and Harder--Narasimhan filtrations. For abelian length categories, Li and Qu~\cite{LQStability} characterized when a stability data can be induced by a stability function.

For finite-dimensional algebras, Igusa~\cite{Igusa} obtained bijections between finite maximal green sequences, finite maximal forward Hom-orthogonal sequences of bricks, and finite Harder--Narasimhan systems (finest stability data with finitely many phases). Li and Qu~\cite{LQ} extended this correspondence to infinite maximal green sequences in abelian length categories.

To study this correspondence in $\mmod A$, we define an $m$-maximal green sequence to be a maximal chain in $\stors A$. For $m=1$, this is a maximal chain of ordinary torsion classes in $\mod A$. In this sense, we generalize the correspondence among the three sets established by Igusa to the extended module category:

\begin{theorem}[Theorem~\ref{thm:finite-sequences}]
There are bijections between the following three sets.
\begin{enumerate}
\renewcommand{\labelenumi}{(\roman{enumi})}
\item Finite complete backward $\hom^{\leq0}$-orthogonal sequences of bricks in $\mmod A$, up to isomorphism.
\item Finite $m$-maximal green sequences in $\stors A$.
\item Finest stability data on $\mmod A$ with a finite phase set, up to order-preserving reindexing.
\end{enumerate}
Under these bijections, a cover with brick $\mathbf{B}$ gives the semistable subcategory $\filt(\mathbf{B})$.
\end{theorem}

A natural question is which infinite $m$-maximal green sequences are induced by finest stability data. The following theorem gives a characterization for this question.

\begin{theorem}[Theorem~\ref{thm:finite-state}]
Let $\cS$ be an $m$-maximal green sequence in $\stors A$. The following conditions are equivalent.
\begin{enumerate}
\item The chain $\cS$ is induced by a stability data on $\mmod A$.
\item For each $\mathbf{X}\in\mmod A$, the torsion parts of $\mathbf{X}$ with respect to the $s$-torsion classes in $\cS$ represent only finitely many isomorphism classes.
\item For every increasing sequence $(\cT_n)_{n\geq1}$ in $\cS$, the union $\bigcup_n\cT_n$ is an $s$-torsion class. For every decreasing sequence $(\cT'_n)_{n\geq1}$ in $\cS$, the union $\bigcup_n(\cT'_n)^\perp$ is an $s$-torsion-free class.
\end{enumerate}
If one of these conditions holds, then the stability data in \textup{(1)} is finest.
\end{theorem}

For $m=1$, the torsion parts of a fixed module form a chain of submodules, so its composition length bounds the number of strict inclusions. Example~\ref{ex:three-vertex-obstruction} gives, for every $m\geq2$, an infinite chain of covers whose hearts are each generated additively by one rigid brick. A fixed object has infinitely many pairwise nonisomorphic torsion parts along this chain. Hence no maximal chain containing these covers is induced by stability data.

The paper is organized as follows. Section~\ref{sec:preliminaries} recalls the results on $s$-torsion pairs and silting mutation used in the proofs. Section~\ref{sec:stability} constructs the chain associated with a stability data. Section~\ref{sec:covers} treats covers in $\ptors A$ with a functorially finite endpoint and finite $m$-maximal green sequences. Section~\ref{sec:infinite-chains} proves Theorem~\ref{thm:finite-state} and investigates the properties of functorially finite $s$-torsion classes in infinite $m$-maximal green sequences.

\section{Preliminaries}\label{sec:preliminaries}

Let $\mathbf{k}$ be an algebraically closed field, $A$ a finite-dimensional $\mathbf{k}$-algebra, $m$ a positive integer, and $\cD=D^b(\mod A)$, where $\mod A$ denotes the category of finitely generated right $A$-modules. For composable arrows $a,b$, the path $ab$ means first $a$, then $b$, as in \cite[Convention]{Zhou}. $P_i$, $I_i$, and $S_i$ denote the indecomposable projective, injective, and simple modules at vertex $i$ respectively. Shifts and triangles are taken in $\cD$; the shift is normalized so that $H^i(\mathbf{X}[1])=H^{i+1}(\mathbf{X})$ for $\mathbf{X}\in\cD$. We write $\cD^{[p,q]}=\cD^{\geq p}\cap\cD^{\leq q}$ for the complexes whose cohomology is concentrated in degrees $p,\ldots,q$.

\begin{definition}[{\cite[Definition~2.2]{Zhou}}]
The \textbf{$m$-extended module category} is
\[
\mmod A=\cD^{[-(m-1),0]}=\{\mathbf{X}\in\cD:H^i(\mathbf{X})=0\text{ for }i\notin[-(m-1),0]\}.
\]
In particular, $1$-$\mod A=\mod A$.
\end{definition}

We always assume that subcategories are full and closed under isomorphism. For subcategories $\cX,\cY$, let $\cX*\cY$ denote the subcategory of middle terms of triangles $\mathbf{X}\to\mathbf{Z}\to\mathbf{Y}\to\mathbf{X}[1]$ with $\mathbf{X}\in\cX$ and $\mathbf{Y}\in\cY$. A subcategory $\cX$ is \textbf{extension-closed} if $\cX*\cX\subseteq\cX$. For a collection of objects $\cX$, we denote by $\filt\cX$ its \textbf{finite extension closure} and by $\add\cX$ the subcategory of direct summands of finite direct sums of its objects. For a single object $\mathbf{M}$, we write $\filt(\mathbf{M})$ and $\add\mathbf{M}$ for $\filt\{\mathbf{M}\}$ and $\add\{\mathbf{M}\}$, respectively. Both $\filt(\varnothing)$ and the empty $*$-product are the zero subcategory.

We write $\hom(-,-)$ for $\hom_\cD(-,-)$. For $A$-modules $M,N$ and $q\geq0$, we have $\ext_A^q(M,N)=\hom(M,N[q])$. A category is \textbf{Hom-finite} if all its morphism spaces are finite-dimensional over $\mathbf{k}$. Let $\cX$ and $\cB$ be full subcategories of $\cD$. The right and left orthogonals of $\cX$ in $\cB$ are, respectively,
\[
\cX^{\perp_\cB}=\{\mathbf{Z}\in\cB:\hom(\cX,\mathbf{Z})=0\},\qquad {}^{\perp_\cB}\cX=\{\mathbf{Z}\in\cB:\hom(\mathbf{Z},\cX)=0\}.
\]
Unless otherwise stated, the right and left orthogonals without a subscript are taken in $\mmod A$.

\begin{definition}
In this paper, an object $\mathbf{B}\in\mmod A$ is a \textbf{brick} if the following conditions hold:
\begin{enumerate}
\item $\operatorname{End}(\mathbf{B})$ is a division algebra.
\item $\hom(\mathbf{B},\mathbf{B}[q])=0$ for all $q<0$.
\end{enumerate}
\end{definition}

In $\cD$, the division algebra $\operatorname{End}(\mathbf{B})$ is isomorphic to $\mathbf{k}$ since $\cD$ is Hom-finite and $\mathbf{k}$ is algebraically closed. For $\mathbf{B}\in\mmod A$, it suffices to check the condition in (2) for $-m<q<0$.
\begin{definition}[{\cite[Definition~3.14]{Gupta}}]
Let $\cT,\cF$ be full subcategories of $\mmod A$.
\begin{enumerate}
\setlength{\itemsep}{0.5\baselineskip}
\item $(\cT,\cF)$ is a \textbf{torsion pair} if, for every $\mathbf{X}\in\mmod A$,
\begin{enumerate}
\item $\hom(\mathbf{X},\cF)=0$ if and only if $\mathbf{X}\in\cT$,
\item $\hom(\cT,\mathbf{X})=0$ if and only if $\mathbf{X}\in\cF$.
\end{enumerate}
\item $(\cT,\cF)$ is a \textbf{positive torsion pair} if it is a torsion pair and $\hom(\cT,\cF[q])=0$ for every $q<0$.
\item $(\cT,\cF)$ is an \textbf{$s$-torsion pair} if the following conditions hold.
\begin{enumerate}
\item $\hom(\cT,\cF)=0$.
\item $\hom(\cT,\cF[-1])=0$.
\item Every $\mathbf{X}\in\mmod A$ lies in a triangle $\mathbf{T}\to\mathbf{X}\to\mathbf{F}\to\mathbf{T}[1]$ with $\mathbf{T}\in\cT$ and $\mathbf{F}\in\cF$.
\end{enumerate}
\end{enumerate}
If $(\cT,\cF)$ is a torsion pair (positive torsion pair, $s$-torsion pair, resp.), we call $\cT$ its \textbf{torsion class} (\textbf{positive torsion class}, \textbf{$s$-torsion class}, resp.) and $\cF$ its \textbf{torsion-free class} (\textbf{positive torsion-free class}, \textbf{$s$-torsion-free class}, resp.).
\end{definition}
The same definitions apply in extension-closed subcategories of triangulated categories, with orthogonals taken in the subcategory and triangles and Hom spaces inherited from the ambient triangulated category. An \textbf{ordinary torsion pair} $(\cT,\cF)$ in an abelian category $\cH$ satisfies $\hom(\cT,\cF)=0$, and every $X\in\cH$ has an exact sequence
\[
0\longrightarrow T\longrightarrow X\longrightarrow F\longrightarrow0,\qquad T\in\cT,\quad F\in\cF.
\]
This sequence is unique up to isomorphism. We write $t_\cT(X)=T$ and $f_\cT(X)=F$. However, for a positive torsion pair $(\cT,\cF)$, a triangle $T\to X\to F\to T[1]$ analogous to the exact sequence above need not exist for every object $X$ \cite[Example~5.3]{Gupta}.

\begin{proposition}\label{prop:torsion-pair-basic}
Let $(\cT,\cF)$ be an $s$-torsion pair in an extension-closed subcategory $\cB\subseteq\mmod A$.
\begin{enumerate}
\setlength{\itemsep}{0.5\baselineskip}
\item \cite[Proposition~3.2]{AET} $\cT={}^{\perp_\cB}\cF$ and $\cF=\cT^{\perp_\cB}$, and both $\cT$ and $\cF$ are closed under extensions and direct summands.
\item \cite[Remark~1.11]{Zhou} \cite[Proposition~4.9]{Gupta} Every $s$-torsion pair in $\mmod A$ is positive. Conversely, every functorially finite positive torsion class in $\mmod A$ is an $s$-torsion class.
\item \cite[Proposition~3.7]{AET} Let $(\cT,\cF)$ be an $s$-torsion pair in $\mmod A$. Every object $\mathbf{X}\in\mmod A$ lies in a \textbf{canonical triangle} with respect to $(\cT,\cT^\perp)$,
\[
t(\mathbf{X})\longrightarrow\mathbf{X}\longrightarrow f(\mathbf{X})\longrightarrow t(\mathbf{X})[1],\qquad t(\mathbf{X})\in\cT,\quad f(\mathbf{X})\in\cT^\perp,
\]
which is unique up to an isomorphism.
\end{enumerate}
When the $s$-torsion pair $(\cT,\cF)$ must be specified, we write $t_\cT$ and $f_\cT$.
\end{proposition}

We call $t_\cT(\mathbf{X})$ the \textbf{torsion part} of $\mathbf{X}$ and $f_\cT(\mathbf{X})$ its \textbf{torsion-free part}.

For an abelian category $\cH$, we write $\tors\cH$ for the poset of ordinary torsion classes in $\cH$. For an extension-closed subcategory $\cB$ of $\mmod A$, we write $\stors\cB$ and $\ptors\cB$ for the posets of $s$-torsion classes and positive torsion classes in $\cB$, respectively. All three posets are ordered by inclusion. We write $\stors A=\stors(\mmod A)$ and $\ptors A=\ptors(\mmod A)$. By Proposition~\ref{prop:torsion-pair-basic}(2), $\stors A$ is a subposet of $\ptors A$, and the two posets have the same functorially finite elements.

Unless otherwise specified, covers and intervals are taken in $\stors A$. For $\cT\subseteq\cT'$ in $\stors A$, the \textbf{interval} and its \textbf{heart} \cite[Definition~3.8]{AET} are
\[
\begin{aligned}
[\cT,\cT']&=\{\cT''\in\stors A:\cT\subseteq\cT''\subseteq\cT'\},\\
\cH_{[\cT,\cT']}&=\cT'\cap\cT^\perp.
\end{aligned}
\]
A strict inclusion $\cT\subsetneq\cT'$ is a \textbf{cover relation}, or a \textbf{cover} shortly, if $[\cT,\cT']=\{\cT,\cT'\}$. We write $\cT\lessdot\cT'$ or $\cT'\gtrdot\cT$.

\begin{proposition}[{\cite[Theorem~3.9 and Lemma~3.11]{AET}}]\label{prop:interval-reduction}
Let $\cB$ be an extension-closed subcategory of a triangulated category $\cE$. The triangles in $\cB$ are those of $\cE$ with all terms in $\cB$, and the negative first extension groups are $\hom_\cE(-,-[-1])$. Let $(\cT,\cF)$ and $(\cT',\cF')$ be $s$-torsion pairs in $\cB$ with $\cT\subseteq\cT'$. Set $\cH_{[\cT,\cT']}=\cT'\cap\cF$. Then:
\begin{enumerate}
\item We have
\begin{equation}\label{eq:interval-reduction}
\cT'=\cT*\cH_{[\cT,\cT']},\qquad\cF=\cH_{[\cT,\cT']}*\cF'.
\end{equation}
\item There are mutually inverse isomorphisms of posets
\[
\Phi:[\cT,\cT']_{\stors\cB}\longrightarrow\stors\cH_{[\cT,\cT']},\qquad\Psi:\stors\cH_{[\cT,\cT']}\longrightarrow[\cT,\cT']_{\stors(\cB)},
\]
defined by $\Phi(\cT'')=\cT''\cap\cF$, and $\Psi(\cX)=\cT*\cX$.
\end{enumerate}
\end{proposition}

Let $\cX$ be a full subcategory of an additive category and $Y$ an object. A \textbf{right $\cX$-approximation} of $Y$ is a morphism $f:X\to Y$ with $X\in\cX$ such that every morphism $X'\to Y$ with $X'\in\cX$ factors through $f$; \textbf{left approximations} are defined dually. The subcategory $\cX$ is \textbf{functorially finite} if every object has both a right and a left $\cX$-approximation.

\begin{definition}[{\cite[Definition~1.13]{Zhou}}]
Let $\cX\subseteq\mmod A$. An object $\mathbf{Z}_0$ is an \textbf{$m$-factor} of $\cX$ if there are objects $\mathbf{Z}_1,\ldots,\mathbf{Z}_m\in\mmod A$ and objects $\mathbf{X}_1,\ldots,\mathbf{X}_m\in\cX$ fitting into triangles
\[
\mathbf{Z}_i\longrightarrow\mathbf{X}_i\longrightarrow\mathbf{Z}_{i-1}\longrightarrow\mathbf{Z}_i[1]\quad(1\leq i\leq m),\qquad\mathbf{X}_i\in\cX,\quad\mathbf{Z}_0,\ldots,\mathbf{Z}_m\in\mmod A.
\]
We denote the subcategory of $m$-factors of $\cX$ by $\fac_m(\cX)$ and write $\fac_m(\mathbf{M})=\fac_m(\add\mathbf{M})$. A subcategory $\cX\subseteq\mmod A$ is \textbf{closed under $m$-factors} if $\fac_m(\cX)\subseteq\cX$.
\end{definition}

\begin{proposition}
The following properties hold for $s$-torsion pairs in $\mmod A$.
\begin{enumerate}
\item \cite[Proposition~1.18]{Zhou} Every $s$-torsion class in $\mmod A$ is closed under $m$-factors.
\item \cite[Remark~2.16]{Zhou} For every functorially finite $s$-torsion class $\cT$ in $\mmod A$, there is an object $\mathbf{M}\in\cT$ such that
\begin{equation}\label{eq:finite-generator}
\cT=\fac_m(\mathbf{M}).
\end{equation}
\item \cite[Corollary~4.8]{Gupta} For an $s$-torsion pair $(\cT,\cF)$ in $\mmod A$, $\cT$ is functorially finite in $\mmod A$ if and only if $\cF$ is functorially finite in $\mmod A$.
\end{enumerate}
\end{proposition}

For bounded $t$-structures, we use the notation and conventions of \cite{Zhou}.
\begin{definition}
For a $t$-structure $(\cC^{\leq0},\cC^{\geq0})$, we write $\cC^{\leq n}=\cC^{\leq0}[-n]$, $\cC^{\geq n}=\cC^{\geq0}[-n]$, and $\cC^{[p,q]}=\cC^{\geq p}\cap\cC^{\leq q}$. The subcategories $\cC^{\leq0}$ and $\cC^{\geq0}$ are its \textbf{aisle} and \textbf{co-aisle}, and $\cH=\cC^{[0,0]}$ is its \textbf{heart}. The $t$-structure is \textbf{bounded} if
\[
\cD=\bigcup_{p\leq q}\cC^{[p,q]}.
\]
For the canonical $t$-structure, $\sigma^{\leq p},\sigma^{\geq p}$ denote the \textbf{truncation functors} and $H^p=\sigma^{\geq p}\sigma^{\leq p}(-)[p]$ denotes the $p$-th \textbf{cohomology functor}. For other $t$-structures, we use matching primes or indices on the aisles, co-aisles, hearts, truncation functors, and cohomology functors. The \textbf{canonical truncation triangle} of $\mathbf{X}$ at degree $p$ is
\[
\sigma^{\leq p}(\mathbf{X})\longrightarrow\mathbf{X}\longrightarrow\sigma^{\geq p+1}(\mathbf{X})\longrightarrow\sigma^{\leq p}(\mathbf{X})[1].
\]
\end{definition}

In an abelian category, a \textbf{simple object} is a nonzero object with no nonzero proper subobject. An abelian category is a \textbf{length category} if every object has a finite composition series.

\begin{proposition}[{\cite[Theorem~1.1]{AET}}]\label{prop:hrs-tilt}
Let $(\cC^{\leq0},\cC^{\geq0})$ be a bounded $t$-structure on $\cD$, and let $(\cT,\cF)$ be an ordinary torsion pair in its heart $\cH=\cC^{\leq0}\cap\cC^{\geq0}$. The \textbf{Happel--Reiten--Smal\o{} (HRS) tilt} at $(\cT,\cF)$ is the bounded $t$-structure $(\widetilde{\cC}^{\leq0},\widetilde{\cC}^{\geq0})$ given by
\[
\widetilde{\cC}^{\leq0}=\cC^{\leq-1}*\cT,\qquad\widetilde{\cC}^{\geq0}=\cF[1]*\cC^{\geq0}.
\]
The \textbf{tilted heart} is
\[
\widetilde{\cH}=\widetilde{\cC}^{\leq0}\cap\widetilde{\cC}^{\geq0}=\cF[1]*\cT.
\]
The original aisle and the tilted aisle satisfy $\cC^{\leq-1}\subseteq\widetilde{\cC}^{\leq0}\subseteq\cC^{\leq0}$, and $\cC^{\leq0}\cap\widetilde{\cC}^{\geq1}=\cF$. Conversely, every aisle $\widetilde{\cC}^{\leq0}$ between $\cC^{\leq-1}$ and $\cC^{\leq0}$ is the aisle of the HRS tilt at a unique ordinary torsion pair in $\cH$, namely $\cT=\widetilde{\cC}^{\leq0}\cap\cH$, and $\cF=\widetilde{\cC}^{\geq1}\cap\cH$.
\end{proposition}
The HRS tilt is \textbf{simple at $\mathbf{B}$} if $\cF=\filt(\mathbf{B})$ for a simple object $\mathbf{B}\in\cH$; in this case $\cT={}^{\perp_\cH}\mathbf{B}$.

\begin{definition}[{\cite[Section~2.2]{GZ}}]
Let $\proj A$ be the category of finitely generated projective right $A$-modules, and let $\mathbf{P}$ be an object of its bounded homotopy category $K^b(\proj A)$. We call $\mathbf{P}$ a \textbf{silting complex} if the following conditions hold.
\begin{enumerate}
\item $\hom_{K^b(\proj A)}(\mathbf{P},\mathbf{P}[q])=0$ for all $q>0$.
\item $\operatorname{thick}(\mathbf{P})=K^b(\proj A)$.
\end{enumerate}
Here $\operatorname{thick}(\mathbf{P})$ is the smallest full triangulated subcategory of $K^b(\proj A)$ containing $\mathbf{P}$ and closed under direct summands.

The complex $\mathbf{P}$ is \textbf{basic} if its indecomposable direct summands are pairwise nonisomorphic. It is \textbf{$(m+1)$-term} if it is isomorphic in $K^b(\proj A)$ to a complex concentrated in degrees $-m,\ldots,0$.
\end{definition}

A silting complex $\mathbf{P}$ induces a bounded $t$-structure on $\cD$ \cite[Lemma~5.3(a)]{KY}. Its aisle and co-aisle are
\[
\begin{aligned}
D^{\leq0}(\mathbf{P}) &=\{\mathbf{X}\in\cD\mid\hom(\mathbf{P},\mathbf{X}[q])=0\text{ for all }q>0\},\\
D^{\geq0}(\mathbf{P}) &=\{\mathbf{X}\in\cD\mid\hom(\mathbf{P},\mathbf{X}[q])=0\text{ for all }q<0\}.
\end{aligned}
\]
We write $\cH(\mathbf{P})$ for its heart. Thus $\mathbf{X}\in\cH(\mathbf{P})$ if and only if $\hom(\mathbf{P},\mathbf{X}[q])=0$ for all $q\ne0$.

\begin{proposition}\label{prop:tstructure-correspondence}
The following statements relate $s$-torsion classes in $\mmod A$ to bounded $t$-structures on $\cD$.
\begin{enumerate}
\item \cite[Proposition~1.9]{Zhou} There is an order isomorphism between
\begin{itemize}
\item the bounded $t$-structures $(\cC^{\leq0},\cC^{\geq0})$ on $\cD$ satisfying $\cD^{\leq-m}\subseteq\cC^{\leq0}\subseteq\cD^{\leq0}$, ordered by inclusion of aisles, and
\item the $s$-torsion classes in $\mmod A$, ordered by inclusion,
\end{itemize}
given by
\[
(\cC^{\leq0},\cC^{\geq0})\longmapsto\cC^{\leq0}\cap\mmod A,
\]
with inverse
\[
\cT\longmapsto (\cD^{\leq-m}*\cT,\cT^\perp[1]*\cD^{\geq0}).
\]
The $s$-torsion-free class corresponding to $\cC^{\leq0}\cap\mmod A$ is $\cC^{\geq1}\cap\mmod A$.

For the $t$-structure $(\cD^{\leq-m}*\cT,\cF[1]*\cD^{\geq0})$ corresponding to $(\cT,\cF)$, write $\cC_\cT^{\leq0}=\cD^{\leq-m}*\cT$ and $\cC_\cT^{\geq0}=\cF[1]*\cD^{\geq0}$, with heart $\cH_\cT$.
\item If $\cT_{-}\subseteq\cT_{+}$ are $s$-torsion classes, then
\[
\cH_{[\cT_{-},\cT_{+}]}=\cC_{\cT_{+}}^{\leq0}\cap\cC_{\cT_{-}}^{\geq1},
\]
where $\cC_{\cT_{-}}$ and $\cC_{\cT_{+}}$ denote the $t$-structures defined in (1). The intersection lies in $\mmod A$, and by (1) it equals $\cT_{+}\cap\cT_{-}^\perp$.
\item \cite[Proposition~7.1]{GZ} Let $(\cT,\cF)$ be an $s$-torsion pair in $\mmod A$. Then $\cT$ is functorially finite if and only if $\cH_\cT$ is a length category. In this case, there is, up to isomorphism, a unique basic $(m+1)$-term silting complex $\mathbf{P}\in K^b(\proj A)$ such that
\[
D^{\leq0}(\mathbf{P})=\cC_\cT^{\leq0},\qquad D^{\geq0}(\mathbf{P})=\cC_\cT^{\geq0}.
\]
Hence $\cH(\mathbf{P})=\cH_\cT$, and
\[
\cT(\mathbf{P}):=D^{\leq0}(\mathbf{P})\cap\mmod A=\cT,\qquad D^{\geq1}(\mathbf{P})\cap\mmod A=\cF.
\]
The assignment $\mathbf{P}\mapsto\cT(\mathbf{P})$ induces a bijection between isomorphism classes of basic $(m+1)$-term silting complexes and functorially finite $s$-torsion classes in $\mmod A$.
\end{enumerate}
\end{proposition}

The simple objects of the length heart $\cH_\cT$ in Proposition~\ref{prop:tstructure-correspondence}(3) form a simple-minded collection. Rickard~\cite[Theorem~5.1]{Rickard} studied such collections in the context of derived equivalences of symmetric algebras.

\begin{definition}[{\cite[Definition~3.2]{KY}}]
Let $\cX=\{\mathbf{X}_1,\ldots,\mathbf{X}_r\}$ be a finite set of pairwise nonisomorphic objects of $\cD$. We call $\cX$ a \textbf{simple-minded collection} if the following conditions hold.
\begin{enumerate}
\item $\operatorname{End}(\mathbf{X}_i)$ is a division algebra for each $i$, and $\hom(\mathbf{X}_i,\mathbf{X}_j)=0$ for $i\ne j$.
\item $\hom(\mathbf{X}_i,\mathbf{X}_j[q])=0$ for all $i,j$ and all $q<0$.
\item $\operatorname{thick}(\cX)=\cD$.
\end{enumerate}
Following \cite[Definition~2.3(2)]{GZ}, we call $\cX$ \textbf{$(m+1)$-term} if $\cX\subseteq\cD^{[-m,0]}$.
\end{definition}

For an abelian length category $\cA$, write $\operatorname{sim}\cA$ for the set of its simple objects up to isomorphism. Let $\mathbf{P}=\bigoplus_{i=1}^n\mathbf{P}_i$ be a basic silting complex with each $\mathbf{P}_i$ indecomposable. We index the simple objects of $\cH=\cH(\mathbf{P})$ by the summands $\mathbf{P}_i$ as follows. Put $\Gamma=\operatorname{End}(\mathbf{P})$. For each $i$, let $S_i$ be the simple top of the indecomposable projective right $\Gamma$-module $\hom(\mathbf{P},\mathbf{P}_i)$. Since $\mathbf{P}$ is basic, the $S_i$ form a complete set of pairwise nonisomorphic simple right $\Gamma$-modules. Let $\mathbf{B}_i$ be the simple object of $\cH$ corresponding to $S_i$ under the equivalence $\hom(\mathbf{P},-):\cH\to\mod\Gamma$ (see \cite[Lemma~5.3(a)]{KY} and \cite[(7.2)]{GZ}). Then $\cX:=\{\mathbf{B}_1,\ldots,\mathbf{B}_n\}=\operatorname{sim}\cH$. Since $\hom(\mathbf{P}_j,\mathbf{B}_i)\simeq\hom_\Gamma(\hom(\mathbf{P},\mathbf{P}_j),S_i)$, we have
\[
\hom(\mathbf{P}_j,\mathbf{B}_i)\ne0\quad\Longleftrightarrow\quad j=i.
\]

We write $\mu_i^+(\mathbf{P})$ and $\mu_i^-(\mathbf{P})$ for the irreducible left and right mutations of $\mathbf{P}$ at $\mathbf{P}_i$, respectively, and use the same signs for the mutations $\mu_i^\pm(\cX)$ at $\mathbf{B}_i$. For more details, we refer to \cite[Definitions~2.30 and~2.34]{AI} for silting mutation and to \cite[Definition~7.5]{KY} for mutation of simple-minded collections.

\begin{proposition}[{\cite[Theorems~6.1 and~7.12]{KY}, \cite[Theorem~2.4]{GZ}}]\label{prop:silting-smc-correspondence}
The assignment $\mathbf{P}\mapsto\operatorname{sim}\cH(\mathbf{P})$ establishes a bijection between basic silting complexes in $K^b(\proj A)$ and simple-minded collections in $\cD$, both taken up to isomorphism. The bijection commutes with left and right mutations at the corresponding objects $\mathbf{P}_i$ and $\mathbf{B}_i$. It restricts to a bijection between basic $(m+1)$-term silting complexes and $(m+1)$-term simple-minded collections.
\end{proposition}

\begin{theorem}[{\cite[Proposition~7.6]{GZ}}]\label{thm:smc-mutation}
Let $\cX=\{\mathbf{B}_1,\ldots,\mathbf{B}_n\}$ be an $(m+1)$-term simple-minded collection. For each $i$ we have
\begin{equation}
\begin{aligned}
\mu_i^+(\cX)\text{ is $(m+1)$-term} &\quad\Longleftrightarrow\quad\mathbf{B}_i\in\mmod A,\\
\mu_i^-(\cX)\text{ is $(m+1)$-term} &\quad\Longleftrightarrow\quad\mathbf{B}_i[-1]\in\mmod A.
\end{aligned}
\end{equation}
At least one of the two mutations at $\mathbf{B}_i$ is $(m+1)$-term.
\end{theorem}

By Proposition~\ref{prop:tstructure-correspondence}(3), a basic $(m+1)$-term silting complex $\mathbf{P}$ corresponds to the functorially finite $s$-torsion class $\cT(\mathbf{P})$. When $\mu_i^+(\mathbf{P})$ or $\mu_i^-(\mathbf{P})$ is again $(m+1)$-term, we call the corresponding $s$-torsion class an irreducible left or right mutation of $\cT(\mathbf{P})$, respectively.

\begin{proposition}\label{prop:simple-mutation}
Let $\mathbf{P}$ be an $(m+1)$-term silting complex and let $(\cT,\cF)$ be its corresponding $s$-torsion pair. Fix $1\leq i\leq n$ and put $\cB_i\coloneqq\filt(\mathbf{B}_i)$.
\begin{enumerate}
\setlength{\itemsep}{0.5\baselineskip}
\item The left mutation $\mu_i^+(\mathbf{P})$ is still $(m+1)$-term if and only if $\mathbf{B}_i\in\mmod A$. In this case the $t$-structure of $\mu_i^+(\mathbf{P})$ is obtained from that of $\mathbf{P}$ by the HRS tilt at $({}^{\perp_\cH}\mathbf{B}_i,\cB_i)$. Writing $(\cT_{\mathrm L},\cF_{\mathrm L})$ for the corresponding $s$-torsion pair, we have
\begin{gather*}
D^{\leq0}(\mu_i^+(\mathbf{P}))=D^{\leq0}(\mathbf{P})\cap{}^{\perp_\cD}\mathbf{B}_i,\qquad D^{\geq0}(\mu_i^+(\mathbf{P}))=\cB_i[1]*D^{\geq0}(\mathbf{P})\\
\cT_{\mathrm L}=\cT\cap{}^\perp\mathbf{B}_i\subsetneq\cT,\qquad\cF_{\mathrm L}=\cB_i*\cF\supsetneq\cF.
\end{gather*}
The interval heart $\cH_{[\cT_{\mathrm L},\cT]}=\filt(\mathbf{B}_i)$ is an abelian length category with unique simple object $\mathbf{B}_i$ up to isomorphism.
\item The right mutation $\mu_i^-(\mathbf{P})$ is $(m+1)$-term if and only if $\mathbf{B}_i[-1]\in\mmod A$. In this case the $t$-structure of $\mu_i^-(\mathbf{P})$ is obtained from that of $\mathbf{P}$ by the inverse HRS tilt at $(\cB_i,\mathbf{B}_i^{\perp_\cH})$. Writing $(\cT_{\mathrm R},\cF_{\mathrm R})$ for the corresponding $s$-torsion pair, we have
\begin{gather*}
D^{\leq0}(\mu_i^-(\mathbf{P}))=D^{\leq0}(\mathbf{P})*\cB_i[-1]\qquad D^{\geq0}(\mu_i^-(\mathbf{P}))=D^{\geq0}(\mathbf{P})\cap\mathbf{B}_i^{\perp_\cD},\\
\cF_{\mathrm R}=\cF\cap(\mathbf{B}_i[-1])^\perp\subsetneq\cF,\qquad\cT_{\mathrm R}=\cT*\cB_i[-1]\supsetneq\cT.
\end{gather*}
The interval heart $\cH_{[\cT,\cT_{\mathrm R}]}=\filt(\mathbf{B}_i[-1])$ is an abelian length category with unique simple object $\mathbf{B}_i[-1]$ up to isomorphism.
\end{enumerate}
The $s$-torsion class $\cT$ has at most $n$ irreducible left mutations and at most $n$ irreducible right mutations.
\end{proposition}

\begin{proof}
The first assertion in (1) follows from Proposition~\ref{prop:silting-smc-correspondence} and Theorem~\ref{thm:smc-mutation}. By \cite[Section~7.3 and Theorem~7.12]{KY}, the left mutation at $\mathbf{P}_i$ induces the HRS tilt at $({}^{\perp_\cH}\mathbf{B}_i,\cB_i)$. By Proposition~\ref{prop:hrs-tilt},
\begin{equation}
D^{\leq0}(\mu_i^+(\mathbf{P}))=D^{\leq0}(\mathbf{P})\cap{}^{\perp_\cD}\mathbf{B}_i,\qquad D^{\geq0}(\mu_i^+(\mathbf{P}))=\cB_i[1]*D^{\geq0}(\mathbf{P})
\end{equation}
Moreover, $D^{\leq0}(\mathbf{P})\cap D^{\geq1}(\mu_i^+(\mathbf{P}))=\cB_i.$ By Proposition~\ref{prop:tstructure-correspondence}(1), intersecting this aisle with $\mmod A$ yields $\cT_{\mathrm L}=\cT\cap{}^\perp\mathbf{B}_i\subseteq\cT$. By part (2) of the same proposition, the second equality implies $\cH_{[\cT_{\mathrm L},\cT]}=\cB_i$. Formula~\eqref{eq:interval-reduction} now determines $\cF_{\mathrm L}=\cB_i*\cF$. Both inclusions in (1) are strict since the interval heart contains $\mathbf{B}_i$.

The objects of $\cB_i$ are precisely those in $\cH$ with all composition factors isomorphic to $\mathbf{B}_i$. Hence $\cB_i$ is a Serre subcategory of $\cH$. In particular, $\cB_i$ is an abelian length category with unique simple object $\mathbf{B}_i$ up to isomorphism.

(2) follows dually. Finally, each of the $n$ summands of $\mathbf{P}$ gives at most one irreducible mutation in each direction.
\end{proof}

\section{Stability data and \texorpdfstring{$m$}{m}-maximal green sequences}\label{sec:stability}

Rudakov~\cite[Definition~1.1]{Rudakov} introduced stability structures on abelian categories. We begin with the definition of stability data on $\mmod A$. The definition of stability data for $\mmod A$ is analogous to those for triangulated categories~\cite{GKR} and for abelian categories~\cite{LQ}.

\begin{definition}\label{def:stability-data}
A \textbf{stability data} on $\mmod A$ is a pair $(\Phi,\{\Pi_\varphi\}_{\varphi\in\Phi})$, where $\Phi$ is a totally ordered set of phases and $\{\Pi_\varphi\}_{\varphi\in\Phi}$ is a family of nonzero extension-closed subcategories of $\mmod A$, each containing the zero object. The family satisfies the following two axioms.
\begin{enumerate}
\item If $\psi>\varphi$, then $\hom(\Pi_\psi,\Pi_\varphi)=0=\hom(\Pi_\psi,\Pi_\varphi[-1])$.
\item Every nonzero object $\mathbf{X}\in\mmod A$ admits a finite filtration
\begin{equation}\label{eq:HN-filtration}
0=\mathbf{X}_0\longrightarrow\mathbf{X}_1\longrightarrow\cdots\longrightarrow\mathbf{X}_r=\mathbf{X}
\end{equation}
such that each morphism $\mathbf{X}_{i-1}\to\mathbf{X}_i$ occurs in a triangle
\[
\mathbf{X}_{i-1}\longrightarrow\mathbf{X}_i\longrightarrow\mathbf{A}_i\longrightarrow\mathbf{X}_{i-1}[1],\qquad 0\ne\mathbf{A}_i\in\Pi_{\varphi_i},\quad\varphi_1>\cdots>\varphi_r.
\]
\end{enumerate}
The nonzero objects of $\Pi_\varphi$ are called \textbf{semistable of phase $\varphi$}, and $\Pi_\varphi$ is called the \textbf{semistable subcategory} of phase $\varphi$. We call \eqref{eq:HN-filtration} a \textbf{Harder--Narasimhan (HN) filtration} and the objects $\mathbf{A}_i$ its \textbf{HN factors}.
\end{definition}

We first give the following lemma whose proof is similar with \cite[Theorem 4.1]{GKR}:

\begin{lemma}
Fix a stability data $(\Phi,\{\Pi_\varphi\})$ on $\mmod A$. For each $\mathbf{X}\in\mmod A$, the HN filtration of $\mathbf{X}$ is unique up to an isomorphism of filtrations inducing the identity on $\mathbf{X}$. In particular, the phases and the isomorphism classes of the HN factors are uniquely determined.
\end{lemma}

A \textbf{filter} in a poset $P$ is a nonempty subset $F\subseteq P$ satisfying the following two conditions.
\begin{enumerate}
\item If $x\in F$ and $x\leq y$ in $P$, then $y\in F$.
\item For any $x,y\in F$, there exists $z\in F$ such that $z\leq x$ and $z\leq y$.
\end{enumerate}
For $\varphi\in P$ we call $\uparrow\varphi=\{\psi\in P:\psi\ge\varphi\}$ the \textbf{principal filter} generated by $\varphi$; thus $\uparrow\varphi\setminus\{\varphi\}=\{\psi\in P:\psi>\varphi\}$. Since $\Phi$ is totally ordered, the smaller of any two elements of $F\subseteq\Phi$ is a lower bound in $F$. Thus a nonempty subset of $\Phi$ is a filter if and only if it is upward closed. We also allow the empty set as a filter of $\Phi$ and write $\filter_0(\Phi)$ for the set of all filters of $\Phi$. For $F\in\filter_0(\Phi)$, write $F^c=\Phi\setminus F$ and define
\[
\cT_F\coloneqq\filt\Bigl(\bigcup_{\varphi\in F}\Pi_\varphi\Bigr),\qquad\cF_F\coloneqq\filt\Bigl(\bigcup_{\varphi\in F^c}\Pi_\varphi\Bigr).
\]
As in Li--Qu \cite[Section~3.1]{LQ}, we set
\[
\cS_\Phi\coloneqq\{\cT_F:F\in\filter_0(\Phi)\}.
\]

For $m=1$, this construction of ordinary torsion pairs from filters of phases is carried out in \cite[Lemmas~3.3 and~3.4]{LQ}; in the triangulated setting, the construction of $t$-structures from cuts (that is, filters) of the set of phases is given in \cite[Lemma~5.1 and Corollary~5.2]{GKR}. The same argument works in $\mmod A$.

\begin{proposition}\label{prop:phase-cuts}
Let $(\Phi,\{\Pi_\varphi\})$ be a stability data on $\mmod A$.
\begin{enumerate}
\item $(\cT_F,\cF_F)$ is an $s$-torsion pair in $\mmod A$ for every filter $F$.
\item The map $F\mapsto\cT_F$ is an order embedding from $\filter_0(\Phi)$, ordered by inclusion, into $\stors A$. For every nonempty family of filters $\{F_i\}_{i\in I}$,
\begin{equation}\label{eq:cut-unions-intersections}
\cT_{\bigcup_iF_i}=\bigcup_i\cT_{F_i},\qquad\cT_{\bigcap_iF_i}=\bigcap_i\cT_{F_i}.
\end{equation}
Also, $\cT_\varnothing=0$ and $\cT_\Phi=\mmod A$.
\item For each $\varphi\in\Phi$, the semistable subcategory $\Pi_\varphi$ satisfies
\[
\Pi_\varphi=\cT_{\uparrow\varphi}\cap\cT_{\uparrow\varphi\setminus\{\varphi\}}^\perp.
\]
\end{enumerate}
\end{proposition}

\begin{proof}
If $\psi\in F$ and $\varphi\notin F$, then $\psi>\varphi$, since $F$ is a filter. Hence $\hom(\Pi_\psi,\Pi_\varphi[q])=0$ for $q=0,-1$. Since the filtrations are finite, these two equalities are preserved under finite extensions: $\hom(\cT_F,\cF_F)=0=\hom(\cT_F,\cF_F[-1])$. For $\mathbf{X}\in\mmod A$, take an HN filtration as in \eqref{eq:HN-filtration}. Choose $0\leq k\leq r$ so that its phases in $F$ are precisely $\varphi_1,\ldots,\varphi_k$. The cone $\mathbf{Y}$ of $\mathbf{X}_k\to\mathbf{X}$ has a filtration with factors $\mathbf{A}_{k+1},\ldots,\mathbf{A}_r$. Thus $\mathbf{X}_k\in\cT_F$ and $\mathbf{Y}\in\cF_F$, which proves (1). By Proposition~\ref{prop:torsion-pair-basic}, the triangle $\mathbf{X}_k\to\mathbf{X}\to\mathbf{Y}\to\mathbf{X}_k[1]$ is the canonical triangle for the pair $(\cT_F,\cF_F)$. In particular, $t_{\cT_F}(\mathbf{X})\simeq\mathbf{X}_k$ and $f_{\cT_F}(\mathbf{X})\simeq\mathbf{Y}$. By uniqueness of HN filtrations, $\mathbf{Y}=0$ if and only if $k=r$, and $\mathbf{X}_k=0$ if and only if $k=0$. Hence $\mathbf{X}\in\cT_F$ if and only if all its HN phases lie in $F$, and $\mathbf{X}\in\cF_F$ if and only if all its HN phases lie outside $F$.

If $F\subsetneq G$, choose $\varphi\in G\setminus F$ and $0\ne\mathbf{X}\in\Pi_\varphi$. Then $\mathbf{X}\in\cT_G$ but $\mathbf{X}\notin\cT_F$, so the inclusion is strict. An object lies in all the $s$-torsion classes $\cT_{F_i}$ if and only if all its HN phases lie in every $F_i$; this proves the second equality in \eqref{eq:cut-unions-intersections}. For the first equality in \eqref{eq:cut-unions-intersections}, the direction ``$\supset$'' is obvious. For the other direction, fix $0\ne\mathbf{X}\in\mmod A$ and suppose that all HN phases of $\mathbf{X}$ lie in $\bigcup_iF_i$. Since $\mathbf{X}$ has only finitely many HN phases, there exists a smallest one among these HN phases, say $\varphi$. Choose $i_0$ with $\varphi\in F_{i_0}$. Since $F_{i_0}$ is a filter, it contains all HN phases of $\mathbf{X}$ and thus $\mathbf{X}\in\cT_{F_{i_0}}$. This proves the first equality and completes (2). For (3), by the proof of (1) and Proposition~\ref{prop:torsion-pair-basic}, a nonzero object belongs to $\cT_{\uparrow\varphi}\cap\cT_{\uparrow\varphi\setminus\{\varphi\}}^\perp$ if and only if all its HN phases are at least $\varphi$ and none is greater than $\varphi$. Thus the intersection is $\Pi_\varphi$.
\end{proof}

\noindent Refinements of stability data will allow us to decide when $\cS_\Phi$ is an $m$-maximal green sequence.

\begin{definition}
We say that the stability data $(\Psi,\{\Pi'_\psi\})$ \textbf{refines} $(\Phi,\{\Pi_\varphi\})$ if there is an order-preserving surjection $r:\Psi\to\Phi$ such that
\[
\Pi_\varphi=\filt\Bigl(\bigcup_{\psi\in r^{-1}(\varphi)}\Pi'_\psi\Bigr)\quad(\varphi\in\Phi).
\]
This is the analogue of the finer--coarser relation of \cite[Definition~5.3]{GKR}. The refinement is \textbf{strict} if $r$ is not bijective. A stability data is \textbf{finest} if it has no strict refinement.
\end{definition}

The next lemma is analogous to \cite[Proposition~3.3]{CRL}.

\begin{lemma}\label{lem:finest-semistable}
Let $(\Phi,\{\Pi_\varphi\})$ be a stability data on $\mmod A$. It is finest if and only if every $\Pi_\varphi$ has only the two trivial $s$-torsion pairs $(0,\Pi_\varphi)$ and $(\Pi_\varphi,0)$. Equivalently, it is finest if and only if
\[
\cT_{\uparrow\varphi\setminus\{\varphi\}}\lessdot\cT_{\uparrow\varphi}\qquad\text{for every }\varphi\in\Phi.
\]
\end{lemma}

\begin{proof}
By Proposition~\ref{prop:phase-cuts}(3) and Proposition~\ref{prop:interval-reduction}(2), the displayed cover relation holds for a phase $\varphi$ if and only if $\Pi_\varphi$ has only the two trivial $s$-torsion pairs.

$(\Rightarrow)$. Suppose the stability data is finest. Assume that for some $\varphi\in\Phi$, $\Pi_\varphi$ has an $s$-torsion pair $(\cX,\cY)$ with $\cX\ne0$ and $\cY\ne0$.

Since $\hom(\cX,\cY)=0=\hom(\cX,\cY[-1])$ and $\Pi_\varphi=\cX*\cY$, every $\mathbf{A}\in\Pi_\varphi$ fits in a canonical triangle
\begin{equation}\label{eq:phase-torsion-decomposition}
\mathbf{X}_{\mathbf{A}}\longrightarrow\mathbf{A}\longrightarrow\mathbf{Y}_{\mathbf{A}}\longrightarrow\mathbf{X}_{\mathbf{A}}[1],\qquad\mathbf{X}_{\mathbf{A}}\in\cX,\quad\mathbf{Y}_{\mathbf{A}}\in\cY.
\end{equation}
Both $\cX$ and $\cY$ are extension-closed (Proposition~\ref{prop:torsion-pair-basic}).

Now replace $\varphi$ with two adjacent phases $\varphi^-<\varphi^+$, both placed where $\varphi$ was; the other phases keep their order. Set $\Pi'_{\varphi^+}=\cX$, $\Pi'_{\varphi^-}=\cY$, and $\Pi'_\psi=\Pi_\psi$ for $\psi\ne\varphi$. Denote the new phase set by $\Psi$.

The condition (1) in Definition~\ref{def:stability-data} holds trivially by our construction. For condition (2), let $0=\mathbf{X}_0\to\cdots\to\mathbf{X}_r=\mathbf{X}$ be the HN filtration with factors $\mathbf{A}_i\in\Pi_{\varphi_i}$. For $\varphi_i=\varphi$, \eqref{eq:phase-torsion-decomposition} gives a two-step filtration $0\to\mathbf{X}_{\mathbf{A}_i}\to\mathbf{A}_i$, with factors $\mathbf{X}_{\mathbf{A}_i}$ at phase $\varphi^+$ and $\mathbf{Y}_{\mathbf{A}_i}$ at phase $\varphi^-$. Replace every $\mathbf{A}_i\in\Pi_\varphi$ by it and delete zero factors. We obtain a filtration of $\mathbf{X}$ with nonzero factors in the $\Pi'_\psi$ and strictly decreasing phases.

Let $r:\Psi\to\Phi$ send $\varphi^+,\varphi^-$ to $\varphi$ and fix the other phases. Then $r$ is an order-preserving surjection, and $\Pi_\varphi=\cX*\cY=\filt(\cX\cup\cY)=\filt\bigcup_{\psi\in r^{-1}(\varphi)}\Pi'_\psi$. Also $r$ is not injective, so the refinement is strict, a contradiction.

$(\Leftarrow)$. Suppose that every $\Pi_\varphi$ has only the two trivial $s$-torsion pairs and that $(\Psi,\{\Pi'_\psi\})$ strictly refines $(\Phi,\{\Pi_\varphi\})$ with map $r:\Psi\to\Phi$. Then $r$ is not injective, so some $\varphi$ has at least two preimages. Choose $\psi_0\in r^{-1}(\varphi)$ that is not the greatest phase in $r^{-1}(\varphi)$. Put $H=\uparrow\psi_0\setminus\{\psi_0\}$ and $F=\uparrow\varphi\setminus\{\varphi\}$. Then $H$ is a filter of $\Psi$, and $r^{-1}(F)\subsetneq H\subsetneq r^{-1}(\uparrow\varphi)$. Since $\Pi_\chi=\filt\bigcup_{\psi\in r^{-1}(\chi)}\Pi'_\psi$ for every $\chi$, Proposition~\ref{prop:phase-cuts}(1)(2) implies
\[
\cT_F\subsetneq\cT_H\subsetneq\cT_{\uparrow\varphi}.
\]
By Proposition~\ref{prop:interval-reduction}(2), $\cT_H$ corresponds to an $s$-torsion class strictly between $0$ and $\Pi_\varphi$ in $\stors\Pi_\varphi$. This gives a nontrivial $s$-torsion pair in $\Pi_\varphi$, a contradiction.
\end{proof}

\begin{definition}
Suppose $A$ is a finite-dimensional algebra. A \textbf{chain} in a poset $P$ is a totally ordered subset of $P$. A chain in $P$ is called a \textbf{maximal chain} if it is not properly contained in any other chain in $P$. An \textbf{$m$-maximal green sequence} is a maximal chain in $\stors A$.
\end{definition}

We remark that an $m$-maximal green sequence may be infinite. Every maximal chain in $\stors A$ contains both $\mmod A$ and $0$, and we write its members in decreasing order, from $\mmod A$ to $0$.

For $m=1$, the equivalence between finest stability data and maximal green sequences was proved in \cite[Theorem~3.5]{LQ}.

\begin{theorem}\label{thm:finest-cuts}
Let $(\Phi,\{\Pi_\varphi\})$ be a stability data on $\mmod A$. It is finest if and only if $\cS_\Phi$ is an $m$-maximal green sequence.
\end{theorem}

\begin{proof}
$(\Leftarrow)$. Suppose that $\cS_\Phi$ is an $m$-maximal green sequence. For each $\varphi\in\Phi$, set $F=\uparrow\varphi\setminus\{\varphi\}$. Since $F$ and $\uparrow\varphi$ differ by one phase, Proposition~\ref{prop:phase-cuts}(2) shows that $\cT_F$ and $\cT_{\uparrow\varphi}$ are adjacent in $\cS_\Phi$. By maximality, $\cT_F\lessdot\cT_{\uparrow\varphi}$. Thus $(\Phi,\{\Pi_\varphi\})$ is finest by Lemma~\ref{lem:finest-semistable}.

$(\Rightarrow)$. Suppose that the stability data is finest. If $\cS_\Phi$ is not an $m$-maximal green sequence, then, since $\cS_\Phi$ is a chain, there is an $s$-torsion class $\cT\in\stors A\setminus\cS_\Phi$ comparable with every member of $\cS_\Phi$. Set
\[
F_-=\bigcup\{F\in\filter_0(\Phi):\cT_F\subsetneq\cT\},\qquad F_+=\bigcap\{F\in\filter_0(\Phi):\cT\subsetneq\cT_F\}.
\]
Since $\cT_\varnothing=0$ and $\cT_\Phi=\mmod A$ belong to $\cS_\Phi$, both families of filters in the definitions of $F_-$ and $F_+$ are nonempty. By \eqref{eq:cut-unions-intersections}, $\cT_{F_-}\subsetneq\cT\subsetneq\cT_{F_+}$. The inclusions are strict because $\cT\notin\cS_\Phi$. Choose $\varphi\in F_+\setminus F_-$ and set $F=\uparrow\varphi\setminus\{\varphi\}$. If $\cT\subsetneq\cT_F$, then $F_+\subseteq F$ by the definition of $F_+$, contrary to $\varphi\in F_+\setminus F$. If $\cT_{\uparrow\varphi}\subsetneq\cT$, then $\uparrow\varphi\subseteq F_-$ by the definition of $F_-$, contrary to $\varphi\notin F_-$. Since $\cT$ is comparable with both $s$-torsion classes, we obtain $\cT_F\subsetneq\cT\subsetneq\cT_{\uparrow\varphi}$. This contradicts $\cT_F\lessdot\cT_{\uparrow\varphi}$ from Lemma~\ref{lem:finest-semistable}. Hence $\cS_\Phi$ is an $m$-maximal green sequence.
\end{proof}

\section{Bricks of covers and finite \texorpdfstring{$m$}{m}-maximal green sequences}\label{sec:covers}

\subsection{Covers with at least one functorially finite \texorpdfstring{$s$}{s}-torsion class}

Let $\cT\lessdot\cT'$ be a cover of two $s$-torsion classes. If, up to isomorphism, $\cH_{[\cT,\cT']}$ contains exactly one brick $\mathbf{B}$, we call $\mathbf{B}$ the \textbf{brick label} of the cover. We call the assignment of the isomorphism class of $\mathbf{B}$ to each such cover the \textbf{brick labelling}. We show that $\cT\lessdot\cT'$ has a brick label if at least one of $\cT$ and $\cT'$ is functorially finite. We begin with the following lemma.

\begin{lemma}\label{lem:heart-slice}
Let $(\cU',\cV')$ be a bounded $t$-structure on a triangulated category $\cD$ with heart $\cH'$. Let $\cU\subsetneq\cU'$ and set $\cV\coloneqq\cU^{\perp_\cD}[1]$. Assume that $\cU[1]\subseteq\cU$ and $\cU={}^{\perp_\cD}(\cV[-1])$. (Note that $(\cU,\cV)$ need not be a $t$-structure). Write $\sigma'^{\leq i}$ and $H'^i$ for the truncation and cohomology functors with respect to $(\cU',\cV')$, respectively. Then
\[
\cH'\cap\cV[-1]=\bigl(H'^0(\cU)\bigr)^{\perp_{\cH'}}.
\]
This subcategory is nonzero and closed under subobjects and extensions in $\cH'$.
\end{lemma}
\begin{proof}
Let $\mathbf{X}\in\cU$ and $\mathbf{N}\in\cH'$. Since $\mathbf{X}\in\cU'$, we have the truncation triangle
\[
\sigma'^{\leq-1}(\mathbf{X})\longrightarrow\mathbf{X}\longrightarrow H'^0(\mathbf{X})\longrightarrow\sigma'^{\leq-1}(\mathbf{X})[1].
\]
Both $\sigma'^{\leq-1}(\mathbf{X})$ and $\sigma'^{\leq-1}(\mathbf{X})[1]$ belong to $\cU'[1]$. Since $\hom(\cU'[1],\mathbf{N})=0$, applying $\hom(-,\mathbf{N})$ to the triangle yields an isomorphism
\[
\hom_{\cH'}(H'^0(\mathbf{X}),\mathbf{N})\xrightarrow{\sim}\hom(\mathbf{X},\mathbf{N}).
\]
This proves the equality. A right $\hom$-orthogonal subcategory in the abelian category $\cH'$ is closed under subobjects and extensions.

Choose $\mathbf{X}\in\cU'\setminus\cU$. Since $\mathbf{X}\notin{}^{\perp_\cD}(\cV[-1])$, there is a nonzero morphism $f\colon\mathbf{X}\to\mathbf{Y}$ for some $\mathbf{Y}\in\cV[-1]$. Take the truncation triangle $\mathbf{Z}\to\mathbf{Y}\to\mathbf{W}\to\mathbf{Z}[1]$ with $\mathbf{Z}\in\cU'$ and $\mathbf{W}\in\cV'[-1]$. Since $\hom(\mathbf{X},\mathbf{W})=0$, $f$ factors through $\mathbf{Z}$. Thus $\mathbf{Z}\ne0$. Since $\cU\subseteq\cU'$, we have $\cV'\subseteq\cV$. Therefore $\mathbf{W}[-1],\mathbf{Y}\in\cV[-1]$, and thus $\mathbf{Z}\in\cV[-1]$ by extension closure.

By boundedness and $\mathbf{Z}\in\cU'$, there is a least integer $r\leq0$ with $H'^r(\mathbf{Z})\ne0$. Since $\cU[1]\subseteq\cU$, we have $\cV[-1]\subseteq\cV$. Hence $\mathbf{Z}[r]\in\cV[-1]$. In the truncation triangle
\begin{equation}
H'^r(\mathbf{Z})\longrightarrow\mathbf{Z}[r]\longrightarrow\mathbf{W}'\longrightarrow H'^r(\mathbf{Z})[1],
\end{equation}
we have $\mathbf{W}'\in\cV'[-1]$. Thus $\mathbf{W}'[-1]\in\cV'[-1]\subseteq\cV[-1]$. It follows that $0\ne H'^r(\mathbf{Z})\in\cH'\cap\cV[-1]$.
\end{proof}

For $m=1$, Demonet--Iyama--Jasso~\cite[Theorem~3.1]{DIJ} proved that if $\cT\subsetneq\cT'$ and $\cT'$ is a functorially finite (ordinary) torsion class, then there is an irreducible left mutation $\cT'\cap{}^\perp\mathbf{B}$ of $\cT'$, with $\mathbf{B}$ a brick, such that $\cT\subseteq\cT'\cap{}^\perp\mathbf{B}\subsetneq\cT'$. We use Lemma~\ref{lem:heart-slice} to prove the analogous statement for $\mmod A$.

\begin{proposition}\label{prop:relative-mutation}
Let $\cT\subsetneq\cT'$ be positive torsion classes, with $\cT'$ functorially finite (hence an $s$-torsion class by Proposition~\ref{prop:torsion-pair-basic}(2)). Then there is a brick $\mathbf{B}\in\cT'\cap\cT^\perp$ such that
\begin{equation}\label{eq:mutated-torsion-class}
\cT'_{\mathbf{B}}\coloneqq\cT'\cap{}^\perp\mathbf{B},\qquad\cT\subseteq\cT'_{\mathbf{B}}\subsetneq\cT'.
\end{equation}
The $s$-torsion class $\cT'_{\mathbf{B}}$ is an irreducible left mutation of $\cT'$; in particular, it is functorially finite. Moreover, $\cH_{[\cT'_{\mathbf{B}},\cT']}=\filt(\mathbf{B})$.
\end{proposition}

\begin{proof}
Suppose $\cT'$ is functorially finite. By Proposition~\ref{prop:torsion-pair-basic}(2), $\cT'$ is an $s$-torsion class. Write $\cF=\cT^\perp$ and $\cF'=(\cT')^\perp$ in $\mmod A$. Set
\[
\begin{aligned}
\cU &\coloneqq\cD^{\leq-m}*\cT,&\cV &\coloneqq\cF[1]*\cD^{\geq0},\\
\cU'&\coloneqq\cD^{\leq-m}*\cT',&\cV'&\coloneqq\cF'[1]*\cD^{\geq0}.
\end{aligned}
\]
By Proposition~\ref{prop:tstructure-correspondence}(1)(3), $(\cU',\cV')$ is a bounded $t$-structure with length heart $\cH'=\cH_{\cT'}$. For $\mathbf{X}\in\cD^{\leq0}$, consider the standard truncation triangle
\[
\sigma^{\leq-m}(\mathbf{X})\longrightarrow\mathbf{X}\longrightarrow\sigma^{\geq-(m-1)}(\mathbf{X})\longrightarrow\sigma^{\leq-m}(\mathbf{X})[1].
\]
Since $\cT\subseteq\cD^{\geq-(m-1)}$, we have $\mathbf{X}\in\cU$ if and only if $\sigma^{\geq-(m-1)}(\mathbf{X})\in\cT$. The same argument applies to $\cU'$ and $\cT'$. Thus $\cU\cap\mmod A=\cT$ and $\cU'\cap\mmod A=\cT'$, so $\cU\subsetneq\cU'$.

We claim that
\[
\cU^{\perp_\cD}=\cV[-1],\qquad {}^{\perp_\cD}(\cV[-1])=\cU.
\]
For $\mathbf{Y}\in(\cD^{\leq-m})^{\perp_\cD}=\cD^{\geq-(m-1)}$, take the standard truncation triangle
\[
\sigma^{\leq0}(\mathbf{Y})\longrightarrow\mathbf{Y}\longrightarrow\sigma^{\geq1}(\mathbf{Y})\longrightarrow\sigma^{\leq0}(\mathbf{Y})[1].
\]
Since $\sigma^{\geq1}(\mathbf{Y})$ and $\sigma^{\geq1}(\mathbf{Y})[-1]$ belong to $\cD^{\geq1}$, applying $\hom(\mathbf{T},-)$ for $\mathbf{T}\in\cT$ yields an isomorphism $\hom(\mathbf{T},\sigma^{\leq0}(\mathbf{Y}))\xrightarrow{\sim}\hom(\mathbf{T},\mathbf{Y})$. As $\sigma^{\leq0}(\mathbf{Y})\in\mmod A$, we have $\mathbf{Y}\in\cU^{\perp_\cD}$ if and only if $\sigma^{\leq0}(\mathbf{Y})\in\cF$. Hence $\cU^{\perp_\cD}=\cF*\cD^{\geq1}=\cV[-1]$.

For $\mathbf{X}\in{}^{\perp_\cD}(\cD^{\geq1})=\cD^{\leq0}$, take the standard truncation triangle
\[
\sigma^{\leq-m}(\mathbf{X})\longrightarrow\mathbf{X}\longrightarrow\sigma^{\geq-(m-1)}(\mathbf{X})\longrightarrow\sigma^{\leq-m}(\mathbf{X})[1].
\]
Since $\sigma^{\leq-m}(\mathbf{X})$ and $\sigma^{\leq-m}(\mathbf{X})[1]$ belong to $\cD^{\leq-m}$, applying $\hom(-,\mathbf{F})$ for $\mathbf{F}\in\cF$ yields an isomorphism $\hom(\sigma^{\geq-(m-1)}(\mathbf{X}),\mathbf{F})\xrightarrow{\sim}\hom(\mathbf{X},\mathbf{F})$. As $\sigma^{\geq-(m-1)}(\mathbf{X})\in\mmod A$ and $\cV[-1]=\cF*\cD^{\geq1}$, we have $\mathbf{X}\in{}^{\perp_\cD}(\cV[-1])$ if and only if $\sigma^{\geq-(m-1)}(\mathbf{X})\in{}^\perp\cF=\cT$. Hence ${}^{\perp_\cD}(\cV[-1])=\cD^{\leq-m}*\cT=\cU$.

Since $(\cT,\cF)$ is positive, we have $\hom(\cT[1],\cF)=\hom(\cT,\cF[-1])=0$. Also, $\hom(\cT[1],\cD^{\geq1})=0$ since $\cT[1]\subseteq\cD^{\leq0}$. Thus $\cT[1]\subseteq{}^{\perp_\cD}(\cV[-1])=\cU$. As a left orthogonal, $\cU$ is closed under extensions. Hence $\cU[1]=\cD^{\leq-m-1}*\cT[1]\subseteq\cU$.

By Lemma~\ref{lem:heart-slice}, $\cH'\cap\cV[-1]$ is nonzero and closed under subobjects in the length category $\cH'$. Choose a simple object $\mathbf{B}$ of $\cH'$ in this intersection. Since $\cD^{\leq-m}\subseteq\cU$ and $\cH'\subseteq\cU'\subseteq\cD^{\leq0}$, we have $\mathbf{B}\in\mmod A$. Thus $\mathbf{B}\in\cT'\cap\cT^\perp$, and $\mathbf{B}$ is a brick since it is simple in a heart.

By Proposition~\ref{prop:simple-mutation}(1), the $s$-torsion class $\cT'_{\mathbf{B}}=\cT'\cap{}^\perp\mathbf{B}$ is an irreducible left mutation of $\cT'$, with $\cH_{[\cT'_{\mathbf{B}},\cT']}=\filt(\mathbf{B})$. Since $\hom(\cT,\mathbf{B})=0$ and $\mathbf{B}\notin{}^\perp\mathbf{B}$, we have $\cT\subseteq\cT'_{\mathbf{B}}\subsetneq\cT'$.
\end{proof}

We now determine the brick label of a cover $\cT\lessdot\cT'$ when $\cT'$ is functorially finite. For $m=1$, the brick labels are described in \cite[Theorems~1.2 and~1.3]{BCZ} and \cite[Remark~3.10]{AET}.

\begin{theorem}\label{thm:canonical-cover}
Let $\cT\lessdot\cT'$ be a cover in $\ptors A$ or in $\stors A$, and suppose that $\cT'$ is functorially finite. Then $\cT$ is a functorially finite $s$-torsion class and an irreducible left mutation of $\cT'$. The inclusion is a cover in both $\ptors A$ and $\stors A$. Up to isomorphism, the heart $\cH_{[\cT,\cT']}$ of the interval $[\cT,\cT']$ contains exactly one brick $\mathbf{B}$. Moreover,
\[
\begin{gathered}
\cH_{[\cT,\cT']}=\filt(\mathbf{B}),\qquad\cT=\cT'\cap{}^\perp\mathbf{B},\\[2pt]
\cT'=\cT*\filt(\mathbf{B})=\filt(\cT\cup\{\mathbf{B}\}).
\end{gathered}
\]
The interval heart $\cH_{[\cT,\cT']}$ is an abelian length category with $\mathbf{B}$ as its unique simple object up to isomorphism.
\end{theorem}

\begin{proof}
By Proposition~\ref{prop:relative-mutation}, there is a brick $\mathbf{B}\in\cT'\cap\cT^\perp$ such that the irreducible left mutation $\cT'_{\mathbf{B}}$ of $\cT'$ satisfies $\cT\subseteq\cT'_{\mathbf{B}}\subsetneq\cT'$. Since $\cT'_{\mathbf{B}}$ is a functorially finite $s$-torsion class, it belongs to both $\ptors A$ and $\stors A$. Thus $\cT=\cT'_{\mathbf{B}}$ by the cover relation, and $\cH_{[\cT,\cT']}=\filt(\mathbf{B})$ by Proposition~\ref{prop:relative-mutation}.

A cover in $\ptors A$ between $s$-torsion classes is a cover in $\stors A$. Conversely, suppose $\cT\lessdot\cT'$ in $\stors A$. If a positive torsion class $\cP$ satisfied $\cT\subsetneq\cP\subsetneq\cT'$, applying Proposition~\ref{prop:relative-mutation} to $\cP\subsetneq\cT'$ would yield an $s$-torsion class $\cQ$ with $\cT\subsetneq\cP\subseteq\cQ\subsetneq\cT'$, a contradiction. Thus the inclusion is a cover in both $\ptors A$ and $\stors A$.

Since $\cT=\cT'_{\mathbf{B}}$, Proposition~\ref{prop:simple-mutation}(1) shows that $\filt(\mathbf{B})$ is an abelian length category with unique simple object $\mathbf{B}$ up to isomorphism. Equation~\eqref{eq:interval-reduction} implies $\cT'=\cT*\filt(\mathbf{B})$, hence $\cT'=\filt(\cT\cup\{\mathbf{B}\})$. The formula for $\cT$ is \eqref{eq:mutated-torsion-class}.
\end{proof}

\begin{corollary}\label{cor:mutation-edges}
Let $\cT'$ be a functorially finite $s$-torsion class. If $\cT$ is an irreducible left mutation of $\cT'$, then $\cT\lessdot\cT'$ in both $\ptors A$ and $\stors A$.
\end{corollary}

\begin{proof}
By Proposition~\ref{prop:simple-mutation}(1), $\cH\coloneqq\cH_{[\cT,\cT']}$ is an abelian length category with a unique simple object $\mathbf{B}$ up to isomorphism. Since $\cH\subseteq\cH_{\cT'}$, we have $\hom(\cH,\cH[-1])=0$. Thus the $s$-torsion classes in $\cH$ are the ordinary torsion classes. Every nonzero torsion class contains $\mathbf{B}$ and hence equals $\cH$. By Proposition~\ref{prop:interval-reduction}(2), $\cT\lessdot\cT'$ in $\stors A$, and hence in $\ptors A$ by Theorem~\ref{thm:canonical-cover}.
\end{proof}

\begin{remark}\label{rem:dual-mutations}
The duals of Proposition~\ref{prop:relative-mutation}, Theorem~\ref{thm:canonical-cover} and Corollary~\ref{cor:mutation-edges} hold with $\cT$ functorially finite and irreducible right mutations in place of irreducible left mutations.
\end{remark}

\subsection{Finite sequences of bricks and \texorpdfstring{$m$}{m}-maximal green sequences}

\noindent For a finite $m$-maximal green sequence $\mmod A=\cT_0\gtrdot\cdots\gtrdot\cT_r=0$, successive applications of Theorem~\ref{thm:canonical-cover} show that each cover $\cT_i\lessdot\cT_{i-1}$ has a brick label $\mathbf{B}_i$. We characterize the sequences $\{\mathbf{B}_k\}_{k=1}^r$ of bricks obtained in this way, in terms of orthogonality and completeness conditions.

\noindent We use the following orthogonality condition; compare \cite[Definition~3.15]{LQ}.

\begin{definition}
A finite sequence $\{\mathbf{B}_k\}_{k=1}^r$ is \textbf{backward $\hom^{\leq0}$-orthogonal} if each $\mathbf{B}_i$ is a brick and
\begin{equation}\label{eq:graded-cross}
\hom(\mathbf{B}_i,\mathbf{B}_j[q])=0\quad(i>j,\ q\le0).
\end{equation}
Let $\cB$ be a full subcategory. A backward $\hom^{\leq0}$-orthogonal sequence is \textbf{complete in $\cB$} if all its terms lie in $\cB$ and no object of $\cB$ can be inserted at any position to obtain a longer backward $\hom^{\leq0}$-orthogonal sequence.
\end{definition}
We now consider the first term of a complete backward $\hom^{\leq0}$-orthogonal sequence.

\begin{lemma}\label{lem:first-graded}
Let $(\cC^{\leq0},\cC^{\geq0})$ and $(\cC'^{\leq0},\cC'^{\geq0})$ be bounded $t$-structures on a Hom-finite triangulated category $\cD$, with $\cC^{\leq0}\subseteq\cC'^{\leq0}$. Set $\cW=\cC'^{\leq0}\cap\cC^{\geq1}$ and $\cH'=\cC'^{[0,0]}$. Suppose $\cH'$ is a length category. If $\{\mathbf{B}_k\}_{k=1}^r$ is a nonempty complete backward $\hom^{\leq0}$-orthogonal sequence in $\cW$, then $\mathbf{B}_1$ is simple in $\cH'$.
\end{lemma}
\begin{proof}
Let $\sigma'^{\leq p},\sigma'^{\geq p}$ and $H'^p$ denote truncation functor and cohomology functor with respect to $(\cC'^{\leq0},\cC'^{\geq0})$. Set
\[
\mathbf{M}=\mathbf{B}_1,\qquad -l=\min\{p\in\bZ:H'^p(\mathbf{M})\ne0\}\leq0.
\]
Choose a simple subobject $\mathbf{S}\hookrightarrow H'^{-l}(\mathbf{M})$. For $\mathbf{N}\in\cC'^{\leq0}$, use the truncation triangles
\begin{equation}
\begin{aligned}
H'^{-l}(\mathbf{M})[l]&\longrightarrow\mathbf{M}\longrightarrow\sigma'^{\geq-l+1}(\mathbf{M})\longrightarrow H'^{-l}(\mathbf{M})[l+1],\\
\sigma'^{\leq-1}(\mathbf{N})&\longrightarrow\mathbf{N}\longrightarrow H'^0(\mathbf{N})\longrightarrow\sigma'^{\leq-1}(\mathbf{N})[1].
\end{aligned}
\end{equation}

Applying $\hom(\mathbf{N}[l],-)$ to the first triangle shows that $\hom(\mathbf{N}[l],\mathbf{M})\simeq\hom(\mathbf{N},H'^{-l}(\mathbf{M}))$, since $\mathbf{N}[l]\in\cC'^{\leq-l}$. Applying $\hom(-,\mathbf{Z})$ to the second shows that $\hom(\mathbf{N},\mathbf{Z})\simeq\hom(H'^0(\mathbf{N}),\mathbf{Z})$ for $\mathbf{Z}\in\cH'$. Taking $\mathbf{Z}=H'^{-l}(\mathbf{M})$ and $\mathbf{Z}=\mathbf{S}$, we obtain
\begin{equation}\label{eq:graded-boundary}
\hom(\mathbf{N}[l],\mathbf{M})\simeq\hom(H'^0(\mathbf{N}),H'^{-l}(\mathbf{M})),\qquad\hom(\mathbf{N},\mathbf{S})\simeq\hom(H'^0(\mathbf{N}),\mathbf{S}).
\end{equation}

Since $\mathbf{M}=\mathbf{B}_1\in\cW$, we have $\mathbf{M}\in\cC^{\geq1}$. For $\mathbf{N}\in\cC^{\leq0}$, the inequality $l\geq0$ implies $\mathbf{N}[l]\in\cC^{\leq0}$, and hence $\hom(\mathbf{N}[l],\mathbf{M})=0$. Equation~\eqref{eq:graded-boundary} and the inclusion $\mathbf{S}\hookrightarrow H'^{-l}(\mathbf{M})$ imply $\hom(\mathbf{N},\mathbf{S})=0$. Hence $\mathbf{S}\in\cW$. If $\mathbf{N}=\mathbf{B}_i$ with $i>1$, equation \eqref{eq:graded-cross} similarly shows that $\hom(\mathbf{N}[l],\mathbf{M})=0$ and thus $\hom(\mathbf{N},\mathbf{S})=0$.

Now assume $\mathbf{M}$ is not simple in $\cH'$. If $l>0$, then $\hom(\mathbf{M}[l],\mathbf{M})=0$ since $\mathbf{M}$ is a brick. Taking $\mathbf{N}=\mathbf{M}$ in \eqref{eq:graded-boundary} shows that $\hom(\mathbf{M},\mathbf{S})=0$. If $l=0$, then $\mathbf{M}\in\cH'$. A composition of $\mathbf{M}\to\mathbf{S}$ with $\mathbf{S}\hookrightarrow\mathbf{M}$ yields an invertible endomorphism of $\mathbf{M}$, hence $\mathbf{M}\simeq\mathbf{S}$, contradicting the assumption that $\mathbf{M}$ is not simple. Thus $\hom(\mathbf{M},\mathbf{S})=0$. For $q<0$, we have $\mathbf{S}[q]\in\cC'^{\geq1}$, so $\hom(\cC'^{\leq0},\mathbf{S}[q])=0$. Since $\mathbf{S}$ is simple in $\cH'$, $\mathbf{S}$ is a brick. Thus $\mathbf{S}$ can be inserted before $\mathbf{B}_1$, contradicting completeness.
\end{proof}

The following Theorem~\ref{thm:finite-sequences} extends the correspondence proved in \cite[Theorem~4.5.1]{YingZhou} from hereditary algebras to arbitrary finite-dimensional algebras. When $m=1$, see also \cite[Theorem~A.3]{KD}.

\begin{theorem}\label{thm:finite-sequences}
There are bijections between the following three sets.
\begin{enumerate}
\renewcommand{\labelenumi}{(\roman{enumi})}
\item Finite complete backward $\hom^{\leq0}$-orthogonal sequences in $\mmod A$, up to isomorphism.
\item Finite $m$-maximal green sequences in $\stors A$.
\item Finest stability data on $\mmod A$ with a finite phase set, up to order-preserving reindexing.
\end{enumerate}
Let $\mmod A=\cT_0\gtrdot\cdots\gtrdot\cT_r=0$ be a chain in (ii). Its image in (i) is the sequence $\{\mathbf{B}_k\}_{k=1}^r$, where $\mathbf{B}_i$ is the unique brick in $\cH_{[\cT_i,\cT_{i-1}]}$. Its image in (iii) is the stability data with semistable subcategories
\[
\Pi_i=\cH_{[\cT_i,\cT_{i-1}]}=\filt(\mathbf{B}_i)\qquad(1\leq i\leq r).
\]
Each $\cT_i$ is a functorially finite $s$-torsion class, and
\begin{equation}\label{eq:finite-chain-classes}
\cT_i=\mmod A\cap\bigcap_{j=1}^i{}^\perp\mathbf{B}_j=\filt(\mathbf{B}_r)*\cdots*\filt(\mathbf{B}_{i+1})\qquad(0\leq i\leq r).
\end{equation}
\end{theorem}
\begin{proof}
(i)$\Rightarrow$(ii). Let $\{\mathbf{B}_k\}_{k=1}^r$ be a sequence in (i). Starting with $\cT_0=\mmod A$, we construct $s$-torsion classes $\cT_i$ by successive irreducible left mutations. For each $\cT_i$, write $\cH_i=\cH_{\cT_i}$ for the heart of the corresponding $t$-structure. Its aisle is $\cC_{\cT_i}^{\leq0}$, with $\cC_{\cT_0}^{\leq0}=\cD^{\leq0}$. By Lemma~\ref{lem:first-graded}, $\mathbf{B}_1$ is simple in $\cH_0=\mod A$. Since $\cT_0$ is functorially finite and $\mathbf{B}_1\in\mmod A$, Propositions~\ref{prop:tstructure-correspondence}(3) and~\ref{prop:simple-mutation}(1) give an irreducible left mutation $\cT_1=\cT_0\cap{}^\perp\mathbf{B}_1$ of $\cT_0$. The corresponding $t$-structure is the simple HRS tilt at $\mathbf{B}_1$, with aisle
\[
\cC_{\cT_1}^{\leq0}=\cC_{\cT_0}^{\leq0}\cap{}^{\perp_\cD}\mathbf{B}_1.
\]
We have $\cH_{[\cT_1,\cT_0]}=\filt(\mathbf{B}_1)$ by Proposition~\ref{prop:simple-mutation}(1), and $\cT_1\lessdot\cT_0$ by Corollary~\ref{cor:mutation-edges}. The $s$-torsion class $\cT_1$ is functorially finite and $\cH_1$ is a length category by Proposition~\ref{prop:tstructure-correspondence}(3).

By \eqref{eq:graded-cross}, the objects $\mathbf{B}_2,\ldots,\mathbf{B}_r$ lie in $\cT_1=\cC_{\cT_1}^{\leq0}\cap\mmod A$. To prove completeness in $\cT_1$, suppose that a brick $\mathbf{C}\in\cT_1$ could be inserted into $\{\mathbf{B}_k\}_{k=2}^r$. Then $\hom(\mathbf{C},\mathbf{B}_1[q])=0$ for $q\le0$, because $\mathbf{C}[-q]\in\cC_{\cT_1}^{\leq0}$. Thus $\mathbf{C}$ could also be inserted into $\{\mathbf{B}_k\}_{k=1}^r$ which is a contradiction. Since $\cT_1=\cC_{\cT_1}^{\leq0}\cap\cD^{\geq-(m-1)}$, Lemma~\ref{lem:first-graded} applies to the remaining sequence whenever it is nonempty. Repeating the construction, one obtains covers $\cT_i\lessdot\cT_{i-1}$ with bricks $\mathbf{B}_i$ and
\[
\cC_{\cT_i}^{\leq0}=\cC_{\cT_{i-1}}^{\leq0}\cap{}^{\perp_\cD}\mathbf{B}_i\qquad(1\leq i\leq r).
\]

We show that $\cT_r=0$. If $\cT_r\ne0$, then $\cD^{\leq-m}\subsetneq\cC_{\cT_r}^{\leq0}$ by Proposition~\ref{prop:tstructure-correspondence}(1). Lemma~\ref{lem:heart-slice} gives a nonzero object of $\cH_r\cap\cD^{\geq-(m-1)}$. Since $\cH_r$ is a length category and $\cH_r\cap\cD^{\geq-(m-1)}$ is closed under subobjects, $\cH_r\cap\cD^{\geq-(m-1)}$ contains a simple object of $\cH_r$. Let $\mathbf{S}$ be such a simple object. For $q\leq0$, $\mathbf{S}[-q]\in\cC_{\cT_r}^{\leq0}$, so the formula for the aisles implies $\hom(\mathbf{S},\mathbf{B}_i[q])=0$ for every $i$. Thus the brick $\mathbf{S}$ can be appended to $\{\mathbf{B}_k\}_{k=1}^r$, contradicting completeness. Hence $\cT_r=0$, and the covers form an $m$-maximal green sequence as in (ii).

(ii)$\Rightarrow$(iii). Let $\{\cT_i\}_{i=0}^r$ be an $m$-maximal green sequence in (ii). Since $\cT_0=\mmod A$ is functorially finite, successive applications of Theorem~\ref{thm:canonical-cover} show that each $\cT_i$ is functorially finite and each cover $\cT_i\lessdot\cT_{i-1}$ has a brick label $\mathbf{B}_i$. Set $\Phi=\{1,\ldots,r\}$ and $\Pi_i=\cH_{[\cT_i,\cT_{i-1}]}=\filt(\mathbf{B}_i)$. For $i>j$, we have $\Pi_i\subseteq\cT_j$ and $\Pi_j\subseteq\cT_j^\perp$. By Proposition~\ref{prop:torsion-pair-basic}(2), $\hom(\Pi_i,\Pi_j[q])=0$ for $q\leq0$. In particular, the bricks satisfy \eqref{eq:graded-cross}. By Proposition~\ref{prop:interval-reduction}(1), $\cT_{i-1}=\cT_i*\Pi_i$ for $1\leq i\leq r$. Start with $\mathbf{X}_r=\mathbf{X}\in\mmod A$. For $k=r,\ldots,1$, put $i=r+1-k$. Since $\mathbf{X}_k\in\cT_{i-1}$, take a triangle
\begin{equation}
\mathbf{X}_{k-1}\longrightarrow\mathbf{X}_k\longrightarrow\mathbf{A}_k\longrightarrow\mathbf{X}_{k-1}[1],\qquad\mathbf{X}_{k-1}\in\cT_i,\quad\mathbf{A}_k\in\Pi_i.
\end{equation}
Since $\mathbf{X}_0\in\cT_r=0$, these triangles yield the filtration
\begin{equation}\label{eq:finite-chain-filtration}
0=\mathbf{X}_0\longrightarrow\mathbf{X}_1\longrightarrow\cdots\longrightarrow\mathbf{X}_r=\mathbf{X}
\end{equation}
with factors $\mathbf{A}_1,\ldots,\mathbf{A}_r$. By Theorem~\ref{thm:canonical-cover}, $\cT_i=\cT_{i-1}\cap{}^\perp\mathbf{B}_i$. Iterating $\cT_{j-1}=\cT_j*\Pi_j$ for $j=i+1,\ldots,r$ yields the second equality in \eqref{eq:finite-chain-classes}. Iterating $\cT_i=\cT_{i-1}\cap{}^\perp\mathbf{B}_i$ implies the first equality in \eqref{eq:finite-chain-classes}.

Since $\mathbf{A}_k\in\Pi_{r-k+1}$, omitting the zero factors in \eqref{eq:finite-chain-filtration}, one obtains an HN filtration of each nonzero $\mathbf{X}$. Thus $(\Phi,\{\Pi_i\}_{i\in\Phi})$ is a stability data. Since $\cT_i\lessdot\cT_{i-1}$, Proposition~\ref{prop:interval-reduction}(2) shows that $\Pi_i$ has only the two trivial $s$-torsion pairs. Hence the stability data is finest by Lemma~\ref{lem:finest-semistable}.

(iii)$\Rightarrow$(i). Let $(\Phi,\{\Pi_i\}_{i\in\Phi})$ be a finest stability data in (iii). Index the phases in increasing order so that $\Phi=\{1,\ldots,r\}$. By Theorem~\ref{thm:finest-cuts}, the chain $\cS_\Phi$ is an $m$-maximal green sequence. The filters of $\Phi$ are $\uparrow i$ for $1\leq i\leq r$, together with $\varnothing$. By Proposition~\ref{prop:phase-cuts}(2), the members of $\cS_\Phi$ in decreasing order are
\[
\mmod A=\cT_{\uparrow 1}\gtrdot\cT_{\uparrow 2}\gtrdot\cdots\gtrdot\cT_{\uparrow r}\gtrdot\cT_\varnothing=0.
\]
Set $\uparrow(r+1)=\varnothing$. For $1\leq i\leq r$, Proposition~\ref{prop:phase-cuts}(3) and Theorem~\ref{thm:canonical-cover} show that $\Pi_i=\cH_{[\cT_{\uparrow(i+1)},\cT_{\uparrow i}]}=\filt(\mathbf{B}_i)$, where $\mathbf{B}_i$ is the unique brick in $\Pi_i$ up to isomorphism. The bricks satisfy \eqref{eq:graded-cross} as in (ii)$\Rightarrow$(iii). Suppose that a brick $\mathbf{C}\in\mmod A$ can be inserted into $\{\mathbf{B}_k\}_{k=1}^r$ after the first $i$ terms, where $0\leq i\leq r$. By Proposition~\ref{prop:phase-cuts}(1), $(\cT_{\uparrow(i+1)},\cF_{\uparrow(i+1)})$ is an $s$-torsion pair, with $\cT_{\uparrow(i+1)}=\filt\{\mathbf{B}_{i+1},\ldots,\mathbf{B}_r\}$ and $\cF_{\uparrow(i+1)}=\filt\{\mathbf{B}_1,\ldots,\mathbf{B}_i\}$. Condition~\eqref{eq:graded-cross} for the enlarged sequence forces $\hom(\cT_{\uparrow(i+1)},\mathbf{C})=\hom(\mathbf{C},\cF_{\uparrow(i+1)})=0$. By Proposition~\ref{prop:torsion-pair-basic}(1), $\mathbf{C}\in\cF_{\uparrow(i+1)}\cap\cT_{\uparrow(i+1)}=0$, a contradiction. Thus the sequence of bricks belongs to (i).

The constructions are mutually inverse as follows. Starting with a brick sequence, we recover $\mathbf{B}_i$ up to isomorphism as the unique brick in $\cH_{[\cT_i,\cT_{i-1}]}$. Starting with a chain, we recover each $\cT_i$ from its bricks by \eqref{eq:finite-chain-classes}. Starting with a finest stability data, we recover each semistable subcategory as $\Pi_i=\filt(\mathbf{B}_i)$. Thus the three maps establish the stated bijections.
\end{proof}

\begin{remark}
For $m=1$, the terms of the sequence $\{\mathbf{B}_k\}_{k=1}^r$ in Theorem~\ref{thm:finite-sequences} lie in $\mod A$, so the conditions for $q<0$ in \eqref{eq:graded-cross} hold automatically. For $m>1$, at the $i$th step of the proof of Theorem~\ref{thm:finite-sequences}, the remaining sequence $\mathbf{B}_i,\ldots,\mathbf{B}_r$ is complete in $\cT_{i-1}$. Lemma~\ref{lem:first-graded} uses the vanishing for $q<0$ to show that $\mathbf{B}_i$ is simple in $\cH_{i-1}$. Thus we may take the simple HRS tilt at $\mathbf{B}_i$.
\end{remark}

The following example shows that the brick condition in Theorem~\ref{thm:finite-sequences} cannot be weakened to the condition that each term has endomorphism algebra $\mathbf{k}$.

\begin{example}
Consider the quiver and algebra of \cite[Example~5.2]{Gupta}:
\[
Q:\quad
\begin{tikzcd}[column sep=large]
1\arrow[r,bend left=28,"\alpha"] & 2\arrow[l,bend left=28,"\beta"]
\end{tikzcd}
\qquad A=\mathbf{k}Q/(\alpha\beta,\beta\alpha).
\]
This is a self-injective Nakayama algebra. For $i=1,2$, let $P_i$ be the indecomposable projective module with top $S_i$ and radical $S_{3-i}$, and set $\mathbf{B}_i=[P_{3-i}\to P_i]$ in degrees $-1,0$, with differential $P_{3-i}\twoheadrightarrow S_{3-i}\hookrightarrow P_i$. The indecomposable objects of $2\text{-}\mod A$ are
\[
S_i,\quad P_i,\quad S_i[1],\quad P_i[1],\quad\mathbf{B}_i\qquad(i=1,2).
\]
The minimal projective resolutions of the simple modules alternate between $P_1$ and $P_2$; they yield $\ext_A^2(S_i,S_j)\simeq\mathbf{k}$ for $i=j$ and zero otherwise. A direct computation of Hom spaces between the terms shows that the sequence $\{\mathbf{M}_i\}_{i=1}^5$ given by
\begin{equation}\label{eq:ordinary-brick-list}
\mathbf{M}_1=S_2,\quad\mathbf{M}_2=P_1,\quad\mathbf{M}_3=\mathbf{B}_1,\quad\mathbf{M}_4=P_2[1],\quad\mathbf{M}_5=S_2[1]
\end{equation}
satisfies \eqref{eq:graded-cross} (for $q<-1$ all such Hom spaces vanish), and each of its terms has endomorphism algebra $\mathbf{k}$. A direct computation shows that no object with endomorphism algebra $\mathbf{k}$ can be inserted into \eqref{eq:ordinary-brick-list} and still satisfy \eqref{eq:graded-cross}; hence \eqref{eq:ordinary-brick-list} is maximal among such objects.

However, \eqref{eq:ordinary-brick-list} is not a complete backward $\hom^{\leq0}$-orthogonal sequence since $\hom(\mathbf{B}_1,\mathbf{B}_1[-1])\simeq\mathbf{k}$ is nonzero.

Consider the phase set $\{1,\ldots,5\}$ with its usual order. The subcategories $\filt(\mathbf{M}_j)$ do not form a stability data. Otherwise, the HN filtration of $S_1$ would end with a triangle
\[
\mathbf{A}\longrightarrow S_1\longrightarrow\mathbf{F}_j\longrightarrow\mathbf{A}[1],\qquad 0\ne\mathbf{F}_j\in\filt(\mathbf{M}_j),\quad\mathbf{A}\in\filt\{\mathbf{M}_{j+1},\ldots,\mathbf{M}_5\}.
\]
Since $\hom(\mathbf{A}[1],\mathbf{F}_j)=0$, the map $\operatorname{End}(\mathbf{F}_j)\to\hom(S_1,\mathbf{F}_j)$ is injective. Hence $\hom(S_1,\mathbf{F}_j)\ne0$. For $j\le4$, $\hom(S_1,\mathbf{M}_j)=0$. Hence $\hom(S_1,\filt(\mathbf{M}_j))=0$. Thus $j=5$ and $\mathbf{A}=0$, so $S_1\in\filt(S_2[1])$. This contradicts $H^0(S_1)\ne0=H^0(\filt(S_2[1]))$.
\end{example}

\begin{remark}
For $m=1$, the bijections in Theorem~\ref{thm:finite-sequences} extend to infinite complete backward Hom-orthogonal sequences of bricks, infinite maximal green sequences, and finest stability data with infinite phase sets (see \cite[Theorem~3.17]{LQ}). For $m\geq2$, Theorem~\ref{thm:finite-sequences} does not in general extend to the infinite case (see Example~\ref{ex:three-vertex-obstruction}). One difficulty is that there is no direct analogue in $\mmod A$ of composition length in an abelian length category. We leave the relation of (i) to (ii) and (iii) for future work. In the next section, we study the relation between infinite $m$-maximal green sequences and finest stability data.
\end{remark}

\section{Infinite \texorpdfstring{$m$}{m}-maximal green sequences}\label{sec:infinite-chains}

We characterize the infinite $m$-maximal green sequences that arise as chains of phase cuts. We then study the positions of functorially finite $s$-torsion classes in an $m$-maximal green sequence.

\subsection{Finest stability data and maximal chains}

Given an $m$-maximal green sequence $\cS$, we ask when $\cS=\cS_\Phi$ for some stability data. We first determine when a directed union of $s$-torsion classes is again an $s$-torsion class. We apply the criterion to the subchains on which the torsion part of a fixed object is constant up to isomorphism.

Let $\cT_i\subseteq\cT_j$ be $s$-torsion classes in $\mmod A$, and fix $\mathbf{X}\in\mmod A$. For $k=i,j$, write $t_k=t_{\cT_k}$ and $f_k=f_{\cT_k}$. By Proposition~\ref{prop:torsion-pair-basic}(3), we may take the canonical triangles of $\mathbf{X}$ as the rows of the following diagram.
\begin{equation}\label{eq:canonical-transition-triangles}
\commutativecells{t_j(\mathbf{X})[1]}
\begin{tikzcd}
t_i(\mathbf{X})\arrow[r,"a_i"]\arrow[d,dashed,"\alpha_{ij}"'] & \mathbf{X}\arrow[r,"b_i"]\arrow[d,equal] & f_i(\mathbf{X})\arrow[r]\arrow[d,dashed,"\beta_{ij}"] & t_i(\mathbf{X})[1]\arrow[d,dashed,"{\alpha_{ij}[1]}"]\\
t_j(\mathbf{X})\arrow[r,"a_j"'] & \mathbf{X}\arrow[r,"b_j"'] & f_j(\mathbf{X})\arrow[r] & t_j(\mathbf{X})[1]
\end{tikzcd}
\end{equation}
Applying $\hom(t_i(\mathbf{X}),-)$ to the lower triangle yields a unique map $\alpha_{ij}$ with $a_j\alpha_{ij}=a_i$, since $\hom(t_i(\mathbf{X}),f_j(\mathbf{X})[q])=0$ for $q=-1,0$. Dually, applying $\hom(-,f_j(\mathbf{X}))$ to the upper triangle induces a unique map $\beta_{ij}$ with $\beta_{ij}b_i=b_j$. Complete the first square to a morphism of triangles. Its third component is $\beta_{ij}$ by uniqueness. The middle vertical map is the identity, so $\alpha_{ij}$ is an isomorphism if and only if $\beta_{ij}$ is. If $t_j(\mathbf{X})\in\cT_i$, the lower row is also a torsion decomposition for $\cT_i$, since $f_j(\mathbf{X})\in\cT_i^\perp$. The two rows are then isomorphic over $\mathbf{X}$ by Proposition~\ref{prop:torsion-pair-basic}(3). The first component of this isomorphism is $\alpha_{ij}$ by uniqueness.

A nonempty poset $I$ is \textbf{directed} if any two elements of $I$ have a common upper bound in $I$. The \textbf{join} of a family in $\stors A$ is its least upper bound, when it exists. We \textbf{do not} assume that $\stors A$ is complete. For related results on unions of ordinary torsion classes in abelian categories, see \cite[Proposition~2.8]{TreffingerHN} and \cite[Lemma~2.6]{TattarTreffinger}. The next theorem uses the morphisms $\alpha_{ij}$ to decide when an increasing union of $s$-torsion classes is again an $s$-torsion class.

\begin{theorem}\label{thm:directed-limit}
Let $\{\cT_i\}_{i\in I}$ be an increasing family of $s$-torsion classes indexed by a nonempty directed poset, so that $\cT_i\subseteq\cT_j$ whenever $i\leq j$, and set $\cT_\infty=\bigcup_{i\in I}\cT_i$. Then $\cT_\infty$ is an $s$-torsion class if and only if, for each $\mathbf{X}\in\mmod A$, there exists $i_{\mathbf{X}}\in I$ such that $\alpha_{i_{\mathbf{X}}j}$ is an isomorphism for all $j\geq i_{\mathbf{X}}$. When these conditions hold, $\cT_\infty$ is the join of the family in $\stors A$. If, in addition, $\cT_\infty$ is functorially finite, then $\cT_\infty=\cT_{i_0}$ for some $i_0\in I$.
\end{theorem}

\begin{proof}
$(\Rightarrow)$. Suppose that $\cT_\infty$ is an $s$-torsion class. Fix $\mathbf{X}\in\mmod A$ and write $t_\infty=t_{\cT_\infty}$. Since $t_\infty(\mathbf{X})\in\cT_\infty$, there is an index $i_{\mathbf{X}}\in I$ with $t_\infty(\mathbf{X})\in\cT_{i_{\mathbf{X}}}$. For $j\geq i_{\mathbf{X}}$, we have $t_\infty(\mathbf{X})\in\cT_j$. Thus the comparison maps $t_{i_{\mathbf{X}}}(\mathbf{X})\to t_\infty(\mathbf{X})$ and $t_j(\mathbf{X})\to t_\infty(\mathbf{X})$ are isomorphisms by the argument following \eqref{eq:canonical-transition-triangles}. By uniqueness, the first map is the composite of $\alpha_{i_{\mathbf{X}}j}$ with the second. Hence $\alpha_{i_{\mathbf{X}}j}$ is an isomorphism.

$(\Leftarrow)$. Suppose that for each $\mathbf{X}$ there is an index $i_{\mathbf{X}}$ such that all $\alpha_{i_{\mathbf{X}}j}$ with $j\geq i_{\mathbf{X}}$ are isomorphisms. Fix $\mathbf{X}\in\mmod A$ and take its canonical triangle with respect to the $s$-torsion pair $(\cT_{i_{\mathbf{X}}},\cT_{i_{\mathbf{X}}}^\perp)$:
\begin{equation}\label{eq:directed-limit-decomposition}
t_{i_{\mathbf{X}}}(\mathbf{X})\longrightarrow\mathbf{X}\longrightarrow f_{i_{\mathbf{X}}}(\mathbf{X})\longrightarrow t_{i_{\mathbf{X}}}(\mathbf{X})[1].
\end{equation}
For any $\mathbf{T}\in\cT_\infty$, choose $i$ with $\mathbf{T}\in\cT_i$ and then $j\geq i,i_{\mathbf{X}}$. By \eqref{eq:canonical-transition-triangles}, $f_{i_{\mathbf{X}}}(\mathbf{X})\simeq f_j(\mathbf{X})$. Thus $\hom(\mathbf{T},f_{i_{\mathbf{X}}}(\mathbf{X}))=\hom(\mathbf{T},f_{i_{\mathbf{X}}}(\mathbf{X})[-1])=0$. Hence $f_{i_{\mathbf{X}}}(\mathbf{X})\in\cT_\infty^\perp$. Also, for $\mathbf{F}\in\cT_\infty^\perp=\bigcap_i\cT_i^\perp$ and $\mathbf{T}\in\cT_i$, we have $\hom(\mathbf{T},\mathbf{F}[-1])=0$. For every $\mathbf{X}\in\mmod A$, the triangle \eqref{eq:directed-limit-decomposition} has first term in $\cT_\infty$ and third term in $\cT_\infty^\perp$. Hence $(\cT_\infty,\cT_\infty^\perp)$ is an $s$-torsion pair. Since $\cT_\infty=\bigcup_i\cT_i$, it is the join of the family.

If $\cT_\infty$ is functorially finite, write $\cT_\infty=\fac_m(\mathbf{M})$ with $\mathbf{M}\in\cT_\infty$, using \eqref{eq:finite-generator}. Choose $i_0$ with $\mathbf{M}\in\cT_{i_0}$. Since $\cT_{i_0}$ is closed under $m$-factors, we get $\cT_\infty=\fac_m(\mathbf{M})\subseteq\cT_{i_0}\subseteq\cT_\infty$. Thus $\cT_\infty=\cT_{i_0}$.
\end{proof}

\begin{remark}
When $m=1$, the canonical maps $t_i(\mathbf{X})\hookrightarrow\mathbf{X}$ identify the objects $t_i(\mathbf{X})$ with submodules of $\mathbf{X}$. For $i\leq j$, the morphism $\alpha_{ij}$ is the inclusion $t_i(\mathbf{X})\subseteq t_j(\mathbf{X})$. Since $\mathbf{X}$ has finite length, there is an index $i_{\mathbf{X}}$ such that $t_{i_{\mathbf{X}}}(\mathbf{X})=t_j(\mathbf{X})$ as submodules of $\mathbf{X}$ for every $j\geq i_{\mathbf{X}}$. Hence $\alpha_{i_{\mathbf{X}}j}$ is an isomorphism for every $j\geq i_{\mathbf{X}}$, as required in Theorem~\ref{thm:directed-limit}.
\end{remark}

A natural question is when a given $m$-maximal green sequence $\cS$ equals $\cS_\Phi$ for some stability data $(\Phi,\{\Pi_\varphi\})$; recall from Section~\ref{sec:stability} that $\cS_\Phi$ is built from filters of phases. For $m=1$, see \cite[Proposition~3.9]{LQ}. For chains of torsion classes indexed by $[0,1]$ in an abelian category, Treffinger~\cite[Definition~2.3 and Theorem~2.14]{TreffingerHN} constructs HN filtrations under finiteness conditions on torsion subobjects.

\begin{theorem}\label{thm:finite-state}
Let $\cS\subseteq\stors A$ be an $m$-maximal green sequence. The following conditions are equivalent:
\begin{enumerate}
\item there is a stability data $(\Phi,\{\Pi_\varphi\})$ on $\mmod A$ such that $\cS_\Phi=\cS$;
\item for every $\mathbf{X}\in\mmod A$, the set of isomorphism classes of $t_\cT(\mathbf{X})$, as $\cT$ ranges over $\cS$, is finite;
\item for every increasing sequence $\{\cT_n\}_{n\geq1}$ in $\cS$, $\bigcup_n\cT_n$ is an $s$-torsion class, and for every decreasing sequence $\{\cT'_n\}_{n\geq1}$ in $\cS$, $\bigcup_n(\cT'_n)^\perp$ is an $s$-torsion-free class.
\end{enumerate}
If one of these conditions holds, then the stability data in \textup{(1)} is finest.
\end{theorem}
\begin{proof}
(1)$\Rightarrow$(2). Fix $\mathbf{X}\in\mmod A$ and an HN filtration $0=\mathbf{X}_0\to\cdots\to\mathbf{X}_n=\mathbf{X}$, with factors $\mathbf{A}_i\in\Pi_{\varphi_i}$ and phases $\varphi_1>\cdots>\varphi_n$. For each $\cT\in\cS=\cS_\Phi$, choose a filter $F\subseteq\Phi$ such that $\cT=\cT_F$. Since $F$ is a filter, the HN phases belonging to $F$ are precisely $\varphi_1,\ldots,\varphi_k$ for some $0\leq k\leq n$. By the proof of Proposition~\ref{prop:phase-cuts}(1), $t_\cT(\mathbf{X})\simeq\mathbf{X}_k$. Therefore the set of isomorphism classes of $t_\cT(\mathbf{X})$, as $\cT$ ranges over $\cS$, has at most $n+1$ elements.

(2)$\Rightarrow$(3). Fix $\mathbf{X}\in\mmod A$. Let $\cT\subseteq\cT'$ be members of $\cS$. If $t_{\cT'}(\mathbf{X})\in\cT$, then $\alpha_{\cT,\cT'}$ is an isomorphism by the argument following \eqref{eq:canonical-transition-triangles}. Conversely, any object isomorphic to $t_\cT(\mathbf{X})$ belongs to $\cT$. Thus
\begin{equation}\label{eq:equal-states-transition}
t_{\cT'}(\mathbf{X})\in\cT\quad\Longleftrightarrow\quad t_\cT(\mathbf{X})\simeq t_{\cT'}(\mathbf{X})\quad\Longleftrightarrow\quad\alpha_{\cT,\cT'}\text{ is an isomorphism}.
\end{equation}

Let $\cA=\{\cT_i:i\in I\}$ be a nonempty subchain of $\cS$. By (2), only finitely many isomorphism classes occur among the objects $t_{\cT_i}(\mathbf{X})$ with $i\in I$; choose $\cT_{i_1},\ldots,\cT_{i_r}\in\cA$ so that every $t_{\cT_i}(\mathbf{X})$ is isomorphic to some $t_{\cT_{i_j}}(\mathbf{X})$. Let $\cT_{i_0}$ be the greatest of $\cT_{i_1},\ldots,\cT_{i_r}$. For every $\cT_i\in\cA$ with $\cT_{i_0}\subseteq\cT_i$, we have $t_{\cT_i}(\mathbf{X})\in\cT_{i_0}$. Hence $\alpha_{\cT_{i_0},\cT_i}$ is an isomorphism by \eqref{eq:equal-states-transition}. Theorem~\ref{thm:directed-limit} and its proof show that $\bigcup\cA$ is an $s$-torsion class and $t_{\bigcup\cA}(\mathbf{X})\simeq t_{\cT_{i_0}}(\mathbf{X})$. This proves the first assertion in (3). By \eqref{eq:equal-states-transition} and \eqref{eq:canonical-transition-triangles}, isomorphic torsion parts have isomorphic torsion-free parts. Thus only finitely many torsion-free parts occur up to isomorphism, and the dual argument implies the second assertion in (3).

(3)$\Rightarrow$(2). If (2) fails for an object $\mathbf{X}\in\mmod A$, choose one member of $\cS$ from each isomorphism class occurring among the objects $t_\cT(\mathbf{X})$. These chosen $s$-torsion classes form an infinite subchain of $\cS$. Every infinite totally ordered set contains a strictly increasing or strictly decreasing sequence. Thus the chosen subchain contains a sequence $\{\cT_n\}_{n\geq1}$ that is strictly increasing or strictly decreasing with respect to inclusion. If the sequence is increasing, then Theorem~\ref{thm:directed-limit} implies $t_{\cT_n}(\mathbf{X})\simeq t_{\cT_{n+1}}(\mathbf{X})$ for all sufficiently large $n$; if it is decreasing, the dual of Theorem~\ref{thm:directed-limit} yields the same conclusion. In either case, this contradicts the choice of pairwise nonisomorphic torsion parts.

(2)$\Rightarrow$(1). Let
\[
\Phi=\{(\cT_-,\cT_+)\in\cS\times\cS:\cT_-\lessdot\cT_+\},\qquad\Pi_{(\cT_-,\cT_+)}=\cT_+\cap\cT_-^\perp.
\]
For $\varphi=(\cT_-,\cT_+)$ and $\psi=(\cT'_-,\cT'_+)$ in $\Phi$, define $\varphi\leq\psi$ by $\cT'_+\subseteq\cT_+$. This order is total: for any two phases, $\cT_+$ and $\cT'_+$ are comparable, and a member of $\cS$ has at most one immediate predecessor. By Proposition~\ref{prop:interval-reduction}(1), each $\Pi_\varphi$ is nonzero; it is extension-closed because both $\cT_+$ and $\cT_-^\perp$ are extension-closed, by Proposition~\ref{prop:torsion-pair-basic}(1). If $\varphi>\psi$, then $\cT_+\subsetneq\cT'_+$. Since $\cT'_-\lessdot\cT'_+$ and $\cS$ is a chain, we have $\cT_+\subseteq\cT'_-$. Thus $\Pi_\varphi\subseteq\cT'_-$ and $\Pi_\psi\subseteq(\cT'_-)^\perp$, so $\hom(\Pi_\varphi,\Pi_\psi[q])=0$ for $q=0,-1$. It remains to construct an HN filtration for each nonzero object.

Fix $0\ne\mathbf{X}\in\mmod A$. For $\cT,\cT'\in\cS$, write $\cT\sim_{\mathbf{X}}\cT'$ if $t_\cT(\mathbf{X})\simeq t_{\cT'}(\mathbf{X})$. If $\cT\subseteq\cT'\subseteq\cT''$ and $\cT\sim_{\mathbf{X}}\cT''$, then $t_{\cT''}(\mathbf{X})\simeq t_\cT(\mathbf{X})\in\cT\subseteq\cT'$. By \eqref{eq:equal-states-transition}, $t_{\cT'}(\mathbf{X})\simeq t_{\cT''}(\mathbf{X})$. Hence the equivalence classes are convex. By (2), there are finitely many equivalence classes. Their convexity and the total order on $\cS$ induce a total order on them. Write them as $\cC_0<\cdots<\cC_r$, where $0\in\cC_0$ and $\mmod A\in\cC_r$. Since $\mathbf{X}\ne0$, $\cC_0\ne\cC_r$, so $r\ge1$.

\smallskip
\noindent\textbf{Claim.} Every equivalence class $\cC$ has a least element $\cL$ and a greatest element $\cR$ (taken in $\cS$), and $t_\cL(\mathbf{X})\simeq t_\cT(\mathbf{X})\simeq t_\cR(\mathbf{X})$ for every $\cT\in\cC$.

\smallskip
\noindent\textbf{Proof of the claim.} We prove the assertion for the greatest element. The assertion for the least element follows by duality. Let $\cR\coloneqq\bigcup_{\cT\in\cC}\cT$. The proof of (2)$\Rightarrow$(3) applied to the nonempty subchain $\cC$ shows that $\cR$ is an $s$-torsion class and that $t_\cR(\mathbf{X})\simeq t_\cT(\mathbf{X})$ for $\cT\in\cC$. If $\cT'\in\cS$ and $\cT'\subseteq\cT$ for some $\cT\in\cC$, then $\cT'\subseteq\cR$; otherwise $\cT\subseteq\cT'$ for all $\cT\in\cC$, so $\cR\subseteq\cT'$. Thus $\cR$ is comparable with every member of $\cS$. Maximality of $\cS$ implies $\cR\in\cS$. Then $\cR\in\cC$ because $t_\cR(\mathbf{X})\simeq t_\cT(\mathbf{X})$, and $\cR$ contains every member of $\cC$; hence $\cR=\max\cC$. This proves the claim.

For $0\leq i\leq r$, let $\cL_i=\min\cC_i$ and $\cR_i=\max\cC_i$. For $1\leq i\leq r$, no member of $\cS$ lies strictly between $\cR_{i-1}$ and $\cL_i$. By maximality of $\cS$, we have $\cR_{i-1}\lessdot\cL_i$. Set $\varphi_i=(\cR_{i-1},\cL_i)$.

Set $\mathbf{X}_i=t_{\cL_i}(\mathbf{X})$ for $0\leq i\leq r$. Since $\cL_0=0$ and $\cL_r,\mmod A\in\cC_r$, we have $\mathbf{X}_0=0$ and $\mathbf{X}_r\simeq\mathbf{X}$. For $1\leq i\leq r$, Proposition~\ref{prop:interval-reduction}(1) yields $\cL_i=\cR_{i-1}*\Pi_{\varphi_i}$. Hence $\mathbf{X}_i$ lies in a triangle
\[
\mathbf{U}\longrightarrow\mathbf{X}_i\longrightarrow\mathbf{A}_i\longrightarrow\mathbf{U}[1],\qquad\mathbf{U}\in\cR_{i-1},\quad\mathbf{A}_i\in\Pi_{\varphi_i}.
\]
Since $\Pi_{\varphi_i}\subseteq\cR_{i-1}^\perp$, this is the canonical triangle of $\mathbf{X}_i$ for $(\cR_{i-1},\cR_{i-1}^\perp)$, so $\mathbf{U}\simeq t_{\cR_{i-1}}(\mathbf{X}_i)$.

Apply the octahedral axiom to $\mathbf{U}\to\mathbf{X}_i\to\mathbf{X}$, where $\mathbf{X}_i\to\mathbf{X}$ is the canonical map for $\cL_i$. We obtain the following commutative diagram:
\[
\begin{tikzcd}[column sep=2em,row sep=1.4em]
\mathbf{U}\arrow[r]\arrow[d,equal] & \mathbf{X}_i\arrow[r]\arrow[d] & \mathbf{A}_i\arrow[r]\arrow[d] & \mathbf{U}[1]\arrow[d,equal] \\
\mathbf{U}\arrow[r] & \mathbf{X}\arrow[r]\arrow[d] & \mathbf{F}\arrow[r]\arrow[d] & \mathbf{U}[1] \\
& f_{\cL_i}(\mathbf{X})\arrow[r,equal]\arrow[d] & f_{\cL_i}(\mathbf{X})\arrow[d] \\
& \mathbf{X}_i[1]\arrow[r] & \mathbf{A}_i[1]
\end{tikzcd}
\]
Since $\mathbf{A}_i\in\cR_{i-1}^\perp$ and $f_{\cL_i}(\mathbf{X})\in\cL_i^\perp\subseteq\cR_{i-1}^\perp$, we have $\mathbf{F}\in\cR_{i-1}^\perp$. Thus $\mathbf{U}\to\mathbf{X}\to\mathbf{F}\to\mathbf{U}[1]$ is the canonical triangle of $\mathbf{X}$ for $(\cR_{i-1},\cR_{i-1}^\perp)$, and $\mathbf{U}\simeq t_{\cR_{i-1}}(\mathbf{X})$. Since $\cR_{i-1},\cL_{i-1}\in\cC_{i-1}$, we obtain
\[
t_{\cR_{i-1}}(\mathbf{X}_i)\simeq\mathbf{U}\simeq t_{\cR_{i-1}}(\mathbf{X})\simeq t_{\cL_{i-1}}(\mathbf{X})=\mathbf{X}_{i-1}.
\]
Thus there exists a triangle $\mathbf{X}_{i-1}\to\mathbf{X}_i\to\mathbf{A}_i\to\mathbf{X}_{i-1}[1]$. Moreover $\mathbf{A}_i\ne0$, since otherwise $\mathbf{X}_{i-1}\simeq\mathbf{X}_i$ and the equivalence classes $\cC_{i-1}$ and $\cC_i$ would coincide. Therefore $0=\mathbf{X}_0\to\mathbf{X}_1\to\cdots\to\mathbf{X}_r\simeq\mathbf{X}$ is an HN filtration, with phases $\varphi_1>\cdots>\varphi_r$. Hence $(\Phi,\{\Pi_\varphi\})$ is a stability data.

Finally, we show that $\cS_\Phi=\cS$. For $\cT'\in\cS$, the set
\[
F_{\cT'}=\{(\cT_-,\cT_+)\in\Phi:\cT_+\subseteq\cT'\}
\]
is a filter: if $\varphi\in F_{\cT'}$ and $\varphi\leq\psi$, then $\cT'_+\subseteq\cT_+\subseteq\cT'$. Now we show $\cT_{F_{\cT'}}=\cT'$. Every $\Pi_\varphi$ with $\varphi\in F_{\cT'}$ is contained in $\cT'$, so $\cT_{F_{\cT'}}\subseteq\cT'$. For the reverse inclusion, let $0\ne\mathbf{Y}\in\cT'$. Write $\cC_0(\mathbf{Y})<\cdots<\cC_s(\mathbf{Y})$ for the equivalence classes of $\sim_{\mathbf{Y}}$, with least and greatest elements $\cL_i(\mathbf{Y})$ and $\cR_i(\mathbf{Y})$, respectively. Since $t_{\cT'}(\mathbf{Y})\simeq\mathbf{Y}\simeq t_{\mmod A}(\mathbf{Y})$, both $\cT'$ and $\mmod A$ belong to $\cC_s(\mathbf{Y})$. Thus $\cL_s(\mathbf{Y})\subseteq\cT'$. For $1\leq i\leq s$, the phase of the $i$th HN factor is $\varphi_i(\mathbf{Y})=(\cR_{i-1}(\mathbf{Y}),\cL_i(\mathbf{Y}))$. Since $\cL_i(\mathbf{Y})\subseteq\cL_s(\mathbf{Y})\subseteq\cT'$, the definition of $F_{\cT'}$ implies $\varphi_i(\mathbf{Y})\in F_{\cT'}$. The $i$th HN factor lies in $\Pi_{\varphi_i(\mathbf{Y})}\subseteq\cT_{F_{\cT'}}$, and $\mathbf{Y}$ is a finite extension of these factors; hence $\mathbf{Y}\in\cT_{F_{\cT'}}$. Thus $\cT'=\cT_{F_{\cT'}}$, which proves $\cS\subseteq\cS_\Phi$. By Proposition~\ref{prop:phase-cuts}, $\cS_\Phi$ is a chain in $\stors A$, so maximality forces $\cS_\Phi=\cS$. By Theorem~\ref{thm:finest-cuts}, any stability data satisfying (1) is finest.
\end{proof}

\begin{example}\label{ex:three-vertex-obstruction}
Let $A=\bC Q/I$, where $Q$ and the six defining relations are given below. Paths are read from left to right.
\[
\begin{tikzpicture}[baseline=(b.base),>=Stealth,line width=.55pt,
  lab/.style={font=\small,fill=white,inner sep=1pt}]
\node (a) at (0,0) {$0$}; \node (b) at (2.8,0) {$1$}; \node (c) at (5.6,0) {$2$};
\foreach \s/\z/\i in {a/b/0,b/c/1}{
  \foreach \angle/\name in {40/t,13/x,-13/y,-40/h}{
    \draw[->] (\s) to[bend left=\angle] node[lab] {$\name_\i$} (\z);
  }
}
\end{tikzpicture}
\qquad
\begin{aligned}
x_0 t_1 &= t_0 x_1, & y_0 x_1-x_0 y_1 &= h_0 t_1,\\
y_0 t_1 &= t_0 y_1, & x_0 h_1-h_0 x_1 &= 2x_0 t_1,\\
h_0 t_1 &= t_0 h_1, & y_0 h_1-h_0 y_1 &= -2y_0 t_1.
\end{aligned}
\]
For every $m\ge2$ there is a chain $\cT_0\gtrdot\cT_1\gtrdot\cdots$ in $\stors A$ whose cover hearts are each generated additively by one rigid brick. No maximal chain containing these covers is induced by stability data.
\end{example}
\begin{proof}
Let $\mathfrak g=\mathfrak{sl}_2(\bC)$ with standard basis $x,y,h$, and let $V_d$ be the irreducible $\mathfrak g$-module of dimension $d$. Define $B_d$ by placing $V_d$ at the three vertices, taking $t_0=t_1=1$, and letting $x_i,y_i,h_i$ act as $x,y,h$. When $t_0,t_1$ are invertible, the relations identify the three spaces of a representation with a single $\mathfrak g$-module, and $A$-linear maps with $\mathfrak g$-linear ones; hence $\hom_A(B_i,B_j)\simeq\hom_{\mathfrak g}(V_i,V_j)$, of dimension $\delta_{ij}$ by Schur's lemma. In an extension $0\to B_j\to M\to B_i\to0$, for $k=0,1$ the two rows of the commutative diagram
\[
\begin{tikzcd}
0\arrow[r] & B_{j,k}\arrow[r]\arrow[d,"t_k^{B_j}"'] & M_k\arrow[r]\arrow[d,"t_k^M"] & B_{i,k}\arrow[r]\arrow[d,"t_k^{B_i}"] & 0\\
0\arrow[r] & B_{j,k+1}\arrow[r] & M_{k+1}\arrow[r] & B_{i,k+1}\arrow[r] & 0
\end{tikzcd}
\]
are exact, and the vertical maps $t_k^{B_j}$ and $t_k^{B_i}$ are identities; the five lemma therefore shows that $t_k:M_k\to M_{k+1}$ is an isomorphism. Identifying $M_0,M_1,M_2$ through these isomorphisms yields an exact sequence of $\mathfrak g$-modules $0\to V_j\to M_1\to V_i\to0$. It splits by complete reducibility of $\mathfrak g$, so $\ext^1_A(B_i,B_j)=0$.

Let $\cF$ consist of the modules on which $t_0,t_1$ are injective. It is easy to see that $\cF$ is closed under submodules. For an extension $0\to L\to M\to N\to0$ with $L,N\in\cF$, the snake lemma at vertices $k,k+1$ yields an exact sequence $\ker t_k^L\to\ker t_k^M\to\ker t_k^N$. Both the first and the third terms vanish, so $M\in\cF$. Thus $\cF$ is a torsion-free class in $\mod A$. Put $\cT={}^{\perp_{\mod A}}\cF$. Let $\cH=\cF[1]*\cT$ be the tilted heart and $\cU$ its aisle. For a nonzero map $f:B_d\to F$ with $F\in\cF$, the vertex maps $f_k$ have a common kernel $U$ because $f_{k+1}=t_k^F\circ f_k$ and $t_k^F$ is injective. For $v\in U$, we have $f_1(xv)=x_0^F f_0(v)=0$, and similarly for $y,h$. Hence $U$ is a proper $\mathfrak g$-submodule of $V_d$, so $U=0$ and $f$ is injective. For $Q=\coker f$, the same snake lemma yields $\ker t_k^F\to\ker t_k^Q\to\coker t_k^{B_d}$. Both the first and the third terms vanish, so $Q\in\cF$.

We claim that $D_d=B_d[1]$ is simple in $\cH$. Let $Y$ be a quotient of $D_d$ in $\cH$, and let $K$ be the kernel of the epimorphism $D_d\twoheadrightarrow Y$. Since $D_d=B_d[1]$ is concentrated in degree $-1$, while $Y$ and $K$ have cohomology only in degrees $-1$ and $0$, applying the cohomology functor to $0\to K\to D_d\to Y\to0$ shows that $H^0(Y)=0$, so $Y\simeq H^{-1}(Y)[1]$, together with an exact sequence
\[
0\longrightarrow H^{-1}(K)\longrightarrow B_d\overset{g}{\longrightarrow}H^{-1}(Y)\longrightarrow H^0(K)\longrightarrow0,
\]
with $H^{-1}(Y)\in\cF$ and $H^0(K)\in\cT$. If $g=0$, then $H^{-1}(Y)\simeq H^0(K)\in\cF\cap\cT=0$, so $Y=0$. If $g\ne0$, the preceding paragraph yields $\ker g=0$ and $\coker g\in\cF$, whence $H^{-1}(K)=H^0(K)=0$ and $K=0$. Thus $D_d$ is simple.

\textbf{Construction of the chain.} Set $\cL_0=0$, $\cL_n=\add(D_1,\ldots,D_n)$ for $n\ge1$, and $\cC_n={}^{\perp_\cH}\cL_n$. Since $\cH$ is Hom-finite, $\cL_n$ is functorially finite in $\cH$. For $X\in\cH$, take a minimal left $\cL_n$-approximation $e_n^X:X\to L_n^X$. Since $L_n^X$ is semisimple, $\im e_n^X$ is a direct summand of $L_n^X$. By minimality, $\im e_n^X=L_n^X$. Thus $e_n^X$ is epic. Set $K_n^X=\ker e_n^X$. For $L\in\cL_n$, applying $\hom_\cH(-,L)$ to the short exact sequence
\begin{equation}\label{eq:canonical sequence of X}
0\longrightarrow K_n^X\longrightarrow X\xrightarrow{\,e_n^X\,} L_n^X\longrightarrow 0
\end{equation}
yields the exact sequence
\[
0\rightarrow\hom_\cH(L_n^X,L)\xrightarrow[\sim]{(e_n^X)^*}\hom_\cH(X,L)\longrightarrow\hom_\cH(K_n^X,L)\longrightarrow\ext^1_\cH(L_n^X,L)=0.
\]
By definition, $(e_n^X)^*$ is epic and thus an isomorphism. The last term vanishes since $\ext^1_\cH(D_i,D_j)=\ext^1_A(B_i,B_j)=0$. Hence $K_n^X\in\cC_n$, so $(\cC_n,\cL_n)$ is a torsion pair in $\cH$ and \eqref{eq:canonical sequence of X} is the torsion decomposition of $X$. This argument also applies when $\cH$ is not a length category.

For $m\ge2$ we have $\cD^{\le-m}\subseteq\cU[1]\subseteq\cU\subseteq\cD^{\le0}$. By Propositions~\ref{prop:hrs-tilt} and~\ref{prop:tstructure-correspondence}, each torsion pair of the heart $\cH$ induces an $s$-torsion class of $\mmod A$; the pair $(\cC_n,\cL_n)$ defines
\[
\cT_n=(\cU[1]*\cC_n)\cap\mmod A.
\]
Set $\cU_n\coloneqq\cU[1]*\cC_n$. For $n\geq1$ we have $\cU[1]\subseteq\cU_n\subseteq\cU_{n-1}\subseteq\cU$, so $\cT_n\subseteq\cT_{n-1}$. By Proposition~\ref{prop:tstructure-correspondence}(2), the interval heart is $\cU_{n-1}\cap\cU_n^{\perp_\cD}$. The inclusions of aisles place this intersection in $\cH=\cU\cap(\cU[1])^{\perp_\cD}$. By Proposition~\ref{prop:hrs-tilt}, $\cU_{n-1}\cap\cH=\cC_{n-1}$ and $\cU_n^{\perp_\cD}\cap\cH=\cL_n$. Hence
\[
\cH_{[\cT_n,\cT_{n-1}]}=\cC_{n-1}\cap\cL_n=\add D_n,
\]
where the last equality follows since $D_n$ is the only simple in $\cL_n$ left orthogonal to $\cL_{n-1}$. The semisimple category $\add D_n$ has exactly two torsion classes, $0$ and $\add D_n$, so Proposition~\ref{prop:interval-reduction}(2) implies $\cT_n\lessdot\cT_{n-1}$.

Let $S(2)$ be the simple module at the sink. Since $S(2)\in\cF$, we can take $X=S(2)[1]\in\cH$ above. For $n\ge1$, write $M_n=K_n^X$ and $W_n[1]=L_n^X$ in the canonical sequence of $X$ with respect to $(\cC_n,\cL_n)$,
\begin{equation}\label{eq:sink-canonical-sequence}
0\longrightarrow M_n\longrightarrow S(2)[1]\xrightarrow{e_n^X}W_n[1]\longrightarrow0,\qquad M_n\in\cC_n,\quad W_n[1]\in\cL_n.
\end{equation}
Here $W_n\in\add(B_1,\ldots,B_n)$. For $1\le d\le n$, applying $\hom_\cH(-,D_d)$ and using $\hom_\cH(M_n,D_d)=0$ yields
\[
\hom_A(W_n,B_d)\simeq\hom_\cH(W_n[1],D_d)\simeq\hom_A(S(2),B_d)\simeq B_{d,2}=V_d.
\]
Since $\dim\hom_A(B_i,B_d)=\delta_{id}$, we get $W_n\simeq\bigoplus_{d=1}^n B_d^{\,d}$. In particular, $e_n^X$ is a nonzero epimorphism in $\cH$. Write $e_n^X=u_n[1]$ for the corresponding map $u_n:S(2)\to W_n$ in $\mod A$. Since $S(2)$ is simple and $u_n\ne0$, $u_n$ is injective. Applying the standard cohomology functors to the triangle associated with \eqref{eq:sink-canonical-sequence} yields an exact sequence in $\mod A$
\[
0\longrightarrow H^{-1}(M_n)\longrightarrow S(2)\xrightarrow{u_n}W_n\longrightarrow H^0(M_n)\longrightarrow0.
\]
Hence $H^{-1}(M_n)=0$ and $H^0(M_n)\simeq\coker u_n$. Thus $M_n\simeq\coker u_n\in\cH\cap\mod A=\cT$. Moreover, $M_n\in\cC_n\cap\mod A\subseteq\cT_n$, and $W_n[1]\in\cL_n$ is right orthogonal to both $\cU[1]$ and $\cC_n$. Thus the canonical sequence yields $M_n\simeq t_{\cT_n}(S(2)[1])$. Finally
\[
\dim M_{n,2}=\sum_{d=1}^n d^2-1,
\]
because $W_{n,2}=\bigoplus_{d=1}^n V_d^{\,d}$ has dimension $\sum_{d=1}^n d^2$ and $S(2)$ is one-dimensional. These dimensions strictly increase with $n$, so $S(2)[1]$ has infinitely many pairwise nonisomorphic torsion parts along the chain $(\cT_n)$. By Theorem~\ref{thm:finite-state}(2), no maximal chain containing these covers is induced by stability data.
\end{proof}

\begin{remark}
When $m=1$, for every $\mathbf{X}\in\mmod A$ the torsion parts $t_\cT(\mathbf{X})$ with $\cT\in\cS$ form a chain of submodules of $\mathbf{X}$, so condition~(2) of Theorem~\ref{thm:finite-state} holds automatically.
\end{remark}

\subsection{Functorially finite \texorpdfstring{$s$}{s}-torsion classes in \texorpdfstring{$m$}{m}-maximal green sequences}

We describe the immediate predecessors and successors of functorially finite $s$-torsion classes in $m$-maximal green sequences; compare \cite[Proposition~3.23]{LQ} for $m=1$.

\begin{proposition}\label{prop:finite-positions}
Let $\cS$ be an $m$-maximal green sequence and let $\cT\in\cS$ be functorially finite. Then
\[
\begin{aligned}
\cT\ne\mmod A &\Longrightarrow\exists\,\cT^+\in\cS:\cT\lessdot\cT^+,\\
\cT\ne0 &\Longrightarrow\exists\,\cT^-\in\cS:\cT^-\lessdot\cT.
\end{aligned}
\]
Here $\cT^+$ and $\cT^-$ are irreducible right and left mutations of $\cT$, respectively. Every infinite $m$-maximal green sequence therefore contains a chain
\[
0=\cT_0\lessdot\cT_1\lessdot\cdots
\]
of functorially finite $s$-torsion classes, obtained by successive irreducible right mutations.
\end{proposition}

\begin{proof}
For the first assertion, assume $\cT\ne\mmod A$. For each $\cT'\in\cS$ with $\cT\subsetneq\cT'$, let $Q_{\cT'}$ be the set of irreducible right mutations of $\cT$ contained in $\cT'$. By the dual of Proposition~\ref{prop:relative-mutation}, $Q_{\cT'}$ is nonempty, and by Proposition~\ref{prop:simple-mutation}, $Q_{\cT'}$ is finite. Since $\cS$ is a chain, the sets $Q_{\cT'}$ are linearly ordered by inclusion. Among the sets $Q_{\cT'}$ obtained when $\cT'$ ranges over all $s$-torsion classes in $\cS$ strictly containing $\cT$, choose one of smallest cardinality, say $Q_{\cT'_0}$. Then $Q_{\cT'_0}\subseteq Q_{\cT'}$ for every $\cT'\in\cS$ with $\cT\subsetneq\cT'$. Choose $\cT^+\in Q_{\cT'_0}$. Then $\cT^+$ is comparable with every member of $\cS$ and hence belongs to $\cS$ by maximality. By the dual of Corollary~\ref{cor:mutation-edges}, $\cT\lessdot\cT^+$ in $\stors A$. The assertion for $\cT^-$ is dual. If $\cS$ is infinite, set $\cT_0=0$ and let $\cT_{n+1}$ be the immediate successor of $\cT_n$ whenever $\cT_n\ne\mmod A$. Every $\cT_n$ is functorially finite by induction. If $\cT_N=\mmod A$, the cover relations force $\cS=\{\cT_0,\ldots,\cT_N\}$, a contradiction.
\end{proof}

Proposition~\ref{prop:finite-positions} gives the following finiteness criterion. The case $m=1$ is also contained in \cite[Proposition~3.23]{LQ}.

\begin{theorem}\label{thm:infinite-nonfinite}
Let $(\Phi,\{\Pi_\varphi\})$ be finest stability data on $\mmod A$. Then $\cS_\Phi$ is finite if and only if every $s$-torsion class in $\cS_\Phi$ is functorially finite.
\end{theorem}

\begin{proof}
By Theorem~\ref{thm:finest-cuts}, $\cS_\Phi$ is an $m$-maximal green sequence.

For the ``if'' part, suppose that every member of $\cS_\Phi$ is functorially finite. If $\#\cS_\Phi=\infty$, we obtain an infinite chain $0=\cT_{F_0}\lessdot\cT_{F_1}\lessdot\cdots$ of functorially finite $s$-torsion classes by Proposition~\ref{prop:finite-positions}. Moreover, we have $\bigcup_{n\geq0}\cT_{F_n}=\cT_{\bigcup_{n\geq0}F_n}$ by Proposition~\ref{prop:phase-cuts}. $\cT_{\bigcup_{n\geq0}F_n}$ belongs to $\cS_\Phi$ and is therefore an $s$-torsion class. Theorem~\ref{thm:directed-limit} shows that $\cT_{\bigcup_{n\geq0}F_n}$ is not functorially finite, a contradiction. Hence $\#\cS_\Phi<\infty$.

For the ``only if'' part, if $\cS_\Phi$ is finite, then each pair of consecutive members of $\cS_\Phi$ forms a cover relation in $\stors A$. Since $\mmod A$ is the greatest element of $\cS_\Phi$ and is functorially finite, successive applications of Theorem~\ref{thm:canonical-cover} show that every member of $\cS_\Phi$ is functorially finite.
\end{proof}

In the proof of Theorem~\ref{thm:infinite-nonfinite}, Proposition~\ref{prop:phase-cuts} implies $\bigcup_{n\geq0}\cT_{F_n}\in\cS_\Phi$. No completeness assumption on $\stors A$ is needed.

\begin{example}
The family of Kronecker representations in \cite[Example~3.24]{LQ} illustrates Theorem~\ref{thm:directed-limit}. Let $A=\mathbf{k}Q$, where $Q:1\rightrightarrows2$. Denote by $V_n$ the representation of dimension $(n+1,n)$ whose arrow maps are $[1_n\ 0]$ and $[0\ 1_n]$, where $1_n$ is the identity matrix, and set $\cI_n=\add\{V_0,\ldots,V_n\}$ and $\cI_\infty=\bigcup_{n\geq0}\cI_n$. The poset $\tors(\mod A)$ contains the covers $\cI_n\lessdot\cI_{n+1}$; each $\cI_n$ is functorially finite, and $\cI_\infty$ is also a torsion class.

To obtain an example in $\mmod A$ from the torsion classes $\cI_n$ in $\mod A$, set $\cT_{<0}=\{\mathbf{X}\in\mmod A:H^0(\mathbf{X})=0\}$, with $\cT_{<0}=0$ for $m=1$. The standard truncation triangle
\[
\sigma^{\leq-1}(\mathbf{X})\longrightarrow\mathbf{X}\longrightarrow H^0(\mathbf{X})\longrightarrow\sigma^{\leq-1}(\mathbf{X})[1],\qquad\mathbf{X}\in\mmod A,
\]
has first term in $\cT_{<0}$ and third term in $\mod A$. Thus $(\cT_{<0},\mod A)$ is an $s$-torsion pair. The assignment
\[
\cX\longmapsto\cT_\cX=\cT_{<0}*\cX=\{\mathbf{X}\in\mmod A:H^0(\mathbf{X})\in\cX\}
\]
defines an order isomorphism from $\tors(\mod A)$ to $[\cT_{<0},\mmod A]$ by Proposition~\ref{prop:interval-reduction}(2). The map $\cX\mapsto\cT_\cX$ preserves covers, and for each cover $\cX\lessdot\cY$ in $\tors(\mod A)$, $\cH_{[\cT_\cX,\cT_\cY]}=\cY\cap\cX^{\perp_{\mod A}}$. Applying Proposition~\ref{prop:tstructure-correspondence}(3) with $m=1$ to $\cI_n$ yields a two-term silting complex. This complex is concentrated in degrees $-1,0$, hence also in degrees $-m,\ldots,0$ for the fixed positive integer $m$. The $s$-torsion class defined by this complex in $\mmod A$ is $\cT_n:=\cT_{\cI_n}$, which is therefore functorially finite. Set $\cT_\infty=\cT_{\cI_\infty}$. Thus
\[
\cT_0\lessdot\cT_1\lessdot\cT_2\lessdot\cdots
\]
is an infinite saturated chain in $\stors A$ induced by irreducible right mutations; the cover $\cT_n\lessdot\cT_{n+1}$ has brick label $V_{n+1}$. $\bigcup_{n\geq0}\cT_n$ is the $s$-torsion class $\cT_\infty$, which is not functorially finite by Theorem~\ref{thm:directed-limit}. Since $\cT_n\subsetneq\cT_{n+1}\subsetneq\cT_\infty$ for every $n$, the chain $(\cT_n)_{n\geq0}$ is not maximal and no $\cT_n\lessdot\cT_\infty$ is a cover.
\end{example}

\section*{Acknowledgments}
The second author is grateful to Professor Jiaqun Wei and Professor Yu Zhou for inspiring discussions on extended module categories during the preparation of this paper.

\section*{Funding}
This work was supported by the National Natural Science Foundation of China [No.~12671052]. The funder had no role in the research, the preparation of the manuscript, or the decision to submit the article for publication.

\medskip
\noindent\textbf{Conflict of interest.} The authors declare no conflicts of interest.

\renewcommand{\bibsection}{\section*{\refname}\phantomsection\addcontentsline{toc}{section}{\refname}}
\bibliographystyle{plain}
\bibliography{references}
\end{document}